\documentclass[12pt]{article}

\usepackage[T1]{fontenc}
\usepackage[colorlinks=true,allcolors=blue]{hyperref}
\usepackage[letterpaper,top=2cm,bottom=2cm,left=3cm,right=3cm,marginparwidth=1.75cm]{geometry}
\usepackage{amsmath,amssymb,amsthm}
\usepackage{tikz}
\usetikzlibrary{arrows.meta,automata}
\theoremstyle{definition}
\newtheorem{definition}{Definition}
\newtheorem{example}[definition]{Example}
\newtheorem{remark}[definition]{Remark}

\theoremstyle{plain}
\newtheorem{lemma}[definition]{Lemma}
\newtheorem{proposition}[definition]{Proposition}
\newtheorem{theorem}[definition]{Theorem}
\newtheorem{corollary}[definition]{Corollary}

\newenvironment{appendixproof}[1]
  {\subsection{Proof of #1}\pushQED{\qed}}
  {\popQED\par}

\title{Stable reconstruction of finite-state $\epsilon$-machines from block distributions}
\author{Paweł Wieczyński\thanks{Ph.D. student, Institute of Computer Science, Polish Academy of Sciences, Warsaw, Poland. Email: \mbox{pawel.wieczynski@ipipan.waw.pl}.}}
\date{}

\begin{document}
\maketitle

\begin{abstract}
We study the reconstruction of finite-state $\epsilon$-machines from stationary block distributions. An $\epsilon$-machine is a minimal predictive model of a stationary process. Two infinite pasts belong to the same causal state when they induce the same conditional distribution of future observations.

We derive an explicit threshold for the total variation distance between the block distributions of two machines. Below this threshold, their symbol-labeled graphs agree up to state relabeling. After matching the states, we bound the total variation distance between the stationary edge distributions by a constant times the distance between the block distributions. We assume a bounded number of states, uniform lower bounds on stationary state probabilities and positive emission probabilities, and uniform separation between the distributions of the next $D$ symbols from distinct states.

If each state has a synchronizing word of length at most $A$ that identifies it with certainty, blocks of length $2A+D+1$ suffice for graph recovery. Once the graphs are matched, blocks of length $A+1$ control the error in the edge probabilities.

Even without synchronizing words, the minimum probability of misclassifying the current state from the last $L$ observations decays exponentially in $L$, uniformly over the class. Thus, for all sufficiently large $L$, the corresponding block lengths are $L+D+1$ and $L+1$. The local Lipschitz constant is independent of $L$.

On each prescribed class satisfying these conditions, a minimum-distance estimator based on block frequencies from a single stationary trajectory is strongly consistent and recovers the correct graph eventually almost surely. Finding a computationally practical reconstruction algorithm with these guarantees remains an open problem.
\end{abstract}

\noindent\textbf{MSC 2020:} Primary 62M05. Secondary 60G10, 60J10.

\noindent\textbf{Keywords:} $\epsilon$-machines, unifilar hidden Markov models, identifiability, Lipschitz stability, synchronization, consistent estimation.

\section{Introduction}
Suppose that we observe a stationary sequence of symbols from a finite alphabet and we want to predict what comes next. We call a finite sequence of symbols a \emph{word}. The infinite past may contain details irrelevant for the prediction, so we group together pasts that assign the same probability to every future word. An $\epsilon$-machine, introduced by Crutchfield and Young~\cite{Crutchfield_Young_1989} and developed by Shalizi and Crutchfield~\cite{Shalizi_Crutchfield_2001}, is a formalization of this idea.

More precisely, two infinite pasts belong to the same \emph{causal state} when their conditional probability distributions on the set of all finite words coincide, modulo the sets of measure zero. As new symbol arrives, the causal state changes. For a stationary ergodic process with finitely many causal states, the set of causal states and their evolution turn out to have a structure of an \emph{edge-emitting hidden Markov model}~\cite{Travers_Crutchfield_2025}. The causal states form a Markov chain, and each transition emits a new symbol. The model has a property of partial determinism, called \emph{unifilarity}: the current state and the emitted symbol together determine the next state. The emitted symbol remains random.

The same evolution mechanism appears in probabilistic deterministic finite automata (PDFA). These automata, with distinguished initial state and finite state, generate finite words in a partially deterministic manner~\cite{Clark_Thollard_2004}. A closely related automata framework employs stationary-process formulation and abandons dependence on initial and final states~\cite{Chattopadhyay_Lipson_2013}. 

Both HMMs and PDFAs can be represented by directed graphs. In the symbol-labeled graph of an $\epsilon$-machine, vertices represent causal states and each edge is labeled by the symbol emitted on that transition. In diagrams that show probabilities, we write $x:p$ on an edge to indicate its symbol $x$ and the probability $p$ of taking that edge given its source state. One of our goals is to recover the graph from a finite sample of symbols.

\paragraph{Uncertainty and synchronization.}
Assume, for now, that the observer knows the entire $\epsilon$-machine, including its graph and emission probabilities. We also assume that the observer sees only emitted symbols, and has no direct access to the evolution of causal states. However, after observing a finite word, he or she has a conditional probability distribution over the possible states. This is uncertainty about the current causal state, distinct from the randomness of the next symbol. One convenient measure of this uncertainty is the smallest probability of guessing the state incorrectly, obtained by choosing the most probable state. Averaging this error over words of a given length, weighted by their probabilities, gives the mean state uncertainty used in Section~\ref{sec:beyond}.

\emph{Synchronization} means learning the current state from the observations. An $\epsilon$-machine is \emph{exactly synchronizable} or \emph{exact} if there exists a finite word after which the observer is certain about the current state. Otherwise, it is called \emph{nonexact}. Once synchronized, unifilarity allows to keep track of subsequent hidden states with no uncertainty. An $\epsilon$-machine is \emph{asymptotically synchronizable} if state uncertainty tends to zero as we observe more symbols, even though it need not ever vanish after a finite word. Travers and Crutchfield's results imply that every finite-state $\epsilon$-machine has exponentially decreasing mean state uncertainty~\cite{Travers_Crutchfield_2011a, Travers_Crutchfield_2011b}. Exactly synchronizable $\epsilon$-machines form a proper subclass of the asymptotically synchronizable $\epsilon$-machines.

\subsection{Existing approaches to estimation}
The statistical problem is to recover the $\epsilon$-machine from one finite sequence of observed symbols. It involves both a discrete object, the graph of causal states and possible symbol-labeled transitions, and numerical parameters, probabilities of these transitions. Several approaches address parts of this problem, with different assumptions and notions of error.

Subtree merging constructs a tree of observed symbol sequences and merges subtrees with similar predictive distributions to reconstruct an $\epsilon$-machine~\cite{Crutchfield_Young_1989}. However, merging subtrees does not necessarily preserve unifilarity, and the reconstructed automaton may have nondeterministic transitions. Although its convergence has been argued under suitable conditions, general statistical consistency guarantees for recovering the underlying $\epsilon$-machine have not been established~\cite{Shalizi_Shalizi_Crutchfield_2002}.

The Causal State Splitting Reconstruction (CSSR) algorithm starts from a single state and iteratively refines a partition of finite words of past observations according to the predictions they give for future symbols, while enforcing deterministic state transitions. For exactly synchronizable $\epsilon$-machines CSSR consistently reconstructs the underlying structure, including its number of states and transition structure, and consistently estimates its emission probabilities~\cite{Shalizi_Shalizi_Crutchfield_2002,Shalizi_Shalizi_2004}. However, its statistical consistency guarantees do not extend to $\epsilon$-machines that are asymptotically but not exactly synchronizable.

In contrast, the GenESeSS algorithm is designed to accommodate asymptotically synchronizable processes. It first identifies an approximately synchronizing word and then constructs the automaton by recursively extending state-identifying words by one symbol, merging candidate states according to the similarity of their one-step predictive distributions. Although GenESeSS provides probably approximately correct (PAC) learning guarantees, these require that conditioning on finite words of past observations gives only finitely many distinct distributions for future observations~\cite{Chattopadhyay_Lipson_2013}. This is a stronger assumption than requiring a finite-state $\epsilon$-machine, whose causal states are defined in terms of infinite pasts.

Weinberger and Feder study minimal finite-state unifilar sources with an irreducible and aperiodic state chain. They do not require a synchronizing word. Each candidate machine has a known initial state and a specified successor for every state and symbol, so the observed word determines a unique path through the machine. Their modified minimum description length criterion assigns a penalty to each additional state. The penalty grows logarithmically with the sample size. They show that the probabilities of selecting an incorrect structure are summable over sample sizes~\cite[Lemma~3 and the subsequent remark]{Weinberger_Feder_1994}. Thus, with probability one, the estimator eventually recovers both the number of states and the transition structure.

Even the two-state process obtained by tossing two biased coins in turn (Example~\ref{ex:alternating-biased-coin}) falls outside the guarantees for CSSR and GenESeSS. Since the state chain has period two, the consistency result of Weinberger and Feder does not apply either.

Henter and Kleijn~\cite[Theorem~2]{Henter_Kleijn_2013} study how to recover the causal states of a process from noisy observations. For processes that CSSR can learn, they give conditions under which a modified version of CSSR recovers the original partition of history suffixes into causal states with probability tending to one. They assume that the noise preserves the set of admissible words up to a prescribed length and that its effect on the predictions for the next symbol is small compared with the separation between distinct predictions.

Bayesian structural inference (BSI) assigns posterior probabilities to candidate $\epsilon$-machine topologies based on observed data~\cite{Strelioff_Crutchfield_2014}. Topologies incompatible with the observed sequence are discarded, making inference feasible for moderately sized candidate sets. However, exhaustive inference scales poorly with the alphabet size and the number of states. Similarly, Dębowski proposed a strongly consistent estimator of the number of causal states, but the procedure is computationally intractable~\cite[Theorem~4]{Debowski_2021}.

Kernel $\epsilon$-machines represent conditional distributions of future observations as points in a reproducing-kernel Hilbert space (RKHS)~\cite{Brodu_Crutchfield_2022}. This approach extends causal-state reconstruction to continuous-valued observations and continuous time. However, it does not provide guarantees for recovering the exact finite-state transition graph, and no PAC or statistical consistency guarantees for the reconstructed $\epsilon$-machine are established.

Classical HMM estimation often uses the Baum-Welch expectation maximization algorithm, to fit transition and emission probabilities for a prescribed number of hidden states. The algorithm iteratively increases the likelihood, but does not guarantee a global maximum~\cite{Baumet_al_1970, Rabiner_1989}. Moreover, unconstrained HMM estimation does not enforce unifilarity or identify hidden states with distinct predictive distributions. Recovering the causal-state graph therefore requires additional structural constraints and model selection.

Automata learning offers algorithms that construct PDFA by merging states with similar distributions of future words. Clark and Thollard \cite{Clark_Thollard_2004} give PAC guarantees for learning the distribution of finite words in Kullback-Leibler divergence. Their bounds depend in part on how well the word distributions from distinct states can be distinguished. Balle, Castro and Gavaldà~\cite{Balle_Castro_Gavalda_2013} show that this dependence is unavoidable in the worst case for the class of algorithms they study. These results concern independent samples of words generated from a designated initial state until termination. In our setting, the data consist of a single stationary sequence and the target is its causal-state graph and transition probabilities.

\subsection{Identifiability and stability as foundations for estimation}
How accurately must we know the distribution of a finite block of observations to recover the symbol-labeled graph of an $\epsilon$-machine? Once the graph is recovered, how large can the error in the stationary edge probabilities be? We ask both questions for a machine started in its stationary distribution, allowing the state chain to be periodic. In Section~\ref{sec:beyond} we show how to answer them even when no finite word synchronizes the machine.

We organize the problem around three connected questions. \emph{Identifiability} asks whether exactly known observation probabilities determine the $\epsilon$-machine uniquely, modulo changing the states labels. It is necessary condition for estimation: based on observations we would not be able to distinguish two different machines that generate the same distribution over observed symbols. \emph{Stability} asks whether small errors in those probabilities imply small errors in the reconstructed machine. \emph{Estimation} then asks how accurately the required observation probabilities can be learned from data and how to perform the reconstruction. Stability provides the quantitative link between the first and third questions.

Finite identifiability itself is established background. Classical automata theory~\cite{Paz_1971}, together with uniqueness of finite-state $\epsilon$-machines~\cite{Travers_Crutchfield_2025}, implies that two nonisomorphic machines with $r$ and $s$ states respectively, are distinguished by some word of length at most $r+s-1$. We call a sufficient length an \emph{identifiability horizon}. A horizon based on state counts can be much larger than one exploiting synchronization and short futures that distinguish states. Our earlier result~\cite{wieczynski2026} gives such a structural horizon for exactly synchronizable $\epsilon$-machines. The present work develops its robustness to errors and a quantitative extension beyond exact synchronization.

When block probabilities are known only approximately, we also need to know how an error in these probabilities affects the recovered model. For state-emitting HMMs with a fixed number of hidden states, several results relate parameter errors to errors in the joint distribution of three consecutive observations. Under suitable assumptions, De Castro, Gassiat and Lacour~\cite[Theorem~6]{Castro_Gassiat_Lacour_2016} obtain such a bound for the emission densities when the models share a transition matrix.  Léhéricy~\cite[Theorem~10]{Lehericy_2018} gives a bound that also allows the transition matrix and the initial distribution to vary. For two-state HMMs, Abraham, Gassiat and Naulet~\cite{Abraham_Gassiat_Naulet_2023} show how parameter recovery becomes less accurate as the emission distributions of the two states approach each other. For an $\epsilon$-machine whose graph is unknown, one must also determine whether the block probabilities are accurate enough to distinguish between different graphs.

\subsection{Current contribution}
Our main contribution is a quantitative reconstruction theory on specified regular classes of finite-state $\epsilon$-machines (Definitions~\ref{def:regular-class} and ~\ref{def:asymptotic-regular-class}). These classes bound the number of states, keep positive transition probabilities and stationary state probabilities away from zero, and require a positive difference between the predictions of distinct states over a finite horizon. The state count bound and predictive separation together give a uniform exponential bound on mean state uncertainty, even for nonexact machines (Lemma~\ref{lem:uniform-state-uncertainty}).

We compare $\epsilon$-machines by the total variation distance between their stationary edge distributions, minimized over states permutations. A stationary edge distribution records the joint probability of a triple: source state, emitted symbol and destination state. This gives a common loss for structure and probabilities, including comparisons between $\epsilon$-machines with different state counts.

For exactly synchronizable $\epsilon$-machines on the same known graph, we derive explicit Lipschitz constants (Theorem~\ref{thm:known-graph-stability}). When the graph is unknown, we derive finite-block error threshold below which the graph is recovered up to states permutation (Theorem~\ref{thm:unknown-graph-stability}). For the broader class of asymptotically synchronizable $\epsilon$-machines we obtain graph recovery and a structural identifiability horizon from mean state uncertainty and predictive separation (Proposition~\ref{thm:asymptotic-graph-recovery} and Theorem~\ref{thm:asymptotic-identifiability}). After matching the graphs, we derive a Lipschitz bound. These explicit structural and numerical bounds are the principal results, extending the earlier exact identifiability theorem~\cite[Theorem 5.2]{wieczynski2026}.

As a statistical consequence, estimators that minimize the discrepancy between empirical and model block probabilities are strongly pointwise consistent in the machine metric on each prescribed regular class. This means that, for each fixed true machine in the class, their error tends to zero almost surely as the sample grows. The conclusion also holds for approximate minimizers with vanishing optimization error (Theorem~\ref{thm:estimation-consistency}). Every finite-state $\epsilon$-machine belongs to an asymptotic regular class satisfying the hypotheses of Corollary~\ref{cor:asymptotic-uniform-stability}. Its margins are positive, and exponential synchronization eventually makes its uncertainty sufficiently small. Thus the theory reaches every finite-state $\epsilon$-machine through suitable class bounds, including nonexact machines. This coverage does not yet provide one data-driven estimator consistent over their entire class. Choosing the bounds from data, making the search practical, and deriving convergence rates remain open problems.

\paragraph{Organization.} Section~\ref{sec:framework} establishes notation and conventions, introduces $\epsilon$-machines, the metric between them, and the problem statement. Section~\ref{sec:exact} develops structural recovery and stability for exactly synchronizable machines. Section~\ref{sec:beyond} extends the argument using approximate synchronization. Section~\ref{sec:estimation} derives consistency on fixed regular classes. Section~\ref{sec:discussion} discusses algorithmic and finite-sample questions. The main text outlines the proof ideas of the graph recovery and stability results. Appendix~\ref{app:proofs} gives the detailed proofs.

\section{Mathematical framework}\label{sec:framework}
\subsection{General setting}
Let $\mathcal{X}$ be a nonempty finite alphabet. We write $\mathcal{X}^n$ for the set of words of length $n$ and $\mathcal{X}^* = \bigcup_{n \geq 0} \mathcal{X}^n$ for the set of all finite words, including the empty word $\lambda$. Thus $\mathcal{X}^0 = \{\lambda\}$. The length of a word $w$ is denoted by $|w|$. We write $vw$ for concatenation of words $v, w \in \mathcal{X}^*$. In particular, a word is a concatenation of alphabet elements, that is $w = x_1 x_2 \cdots x_{|w|}$.

An \emph{edge-emitting hidden Markov model} (HMM) is a triple $M = (\mathcal{S}, \mathcal{X}, \{T^{(x)}: x \in \mathcal{X}\})$, where $\mathcal{S} = \{s_1, \ldots, s_K\}$ is a nonempty finite set of hidden states and each $T^{(x)}$ is a nonnegative $K \times K$ matrix. The matrix $T = \sum_{x \in \mathcal{X}} T^{(x)}$ is stochastic, that is $\sum_{j=1}^K T_{ij} = 1$ for every $i$. The entry $T_{ij}^{(x)}$ is the probability of moving from $s_i$ to $s_j$ while emitting $x$.\footnote{In the \emph{state-emitting} convention, widely used in engineering, each hidden state has its own distribution over observed symbols. Travers~\cite{Travers_2014} gives conversions in both directions that preserve the stationary probability of every finite word. A state-emitting HMM can be converted to an edge-emitting HMM on the same hidden states. A conversion in the opposite direction, from edge-emitting to state-emitting, may require increased number of hidden states~\cite{Vidyasagar_2011}.}

We realize the model on the probability space $(\Omega, \mathcal{F}, P)$, where
\begin{align*}
    \Omega = (\mathcal{S} \times \mathcal{X})^{\mathbb{Z}},
    \qquad \mathcal{F} = \sigma(S_t, X_t: t \in \mathbb{Z}),
\end{align*}
and $S_t$ and $X_t$ are the coordinate random variables giving the hidden state and observed symbol at time $t$. Our time convention is that $X_{t+1}$ is emitted during the transition from $S_t$ to $S_{t+1}$. More precisely, with $\mathcal{F}_t = \sigma(S_u, X_u: u \leq t)$, the model law satisfies
\begin{align*}
    P(S_{t+1} = s_j, X_{t+1} = x \mid \mathcal{F}_t) = T_{ij}^{(x)}
    \quad \text{on } \{S_t = s_i\}, \quad P\text{-almost surely}.
\end{align*}
Thus the next state and symbol depend on the joint past only through the current state.

Throughout this paper, $P$ is stationary and ergodic under the left shift $U$, which sends a trajectory $(s_t, x_t)_{t \in \mathbb{Z}}$ to $(s_{t+1}, x_{t+1})_{t \in \mathbb{Z}}$. Stationarity means that $P(U^{-1} A) = P(A)$ for every $A \in \mathcal{F}$. Ergodicity means that every shift-invariant event has probability zero or one. The observable process $(X_t)_{t \in \mathbb{Z}}$ is therefore stationary and ergodic as well. We call the distribution of $(X_t)_{t \in \mathbb{Z}}$ the \emph{observable law}. It is the marginal of $P$ on $\mathcal{X}^{\mathbb{Z}}$, and we also denote it by $P$ when only observations are involved.

For integers $a \leq b$, write $X_a^b = (X_a, \ldots, X_b)$, and set $X_a^{a-1} = \lambda$. For $w = x_1 \cdots x_n \in \mathcal{X}^n$, put $T^{(w)} = T^{(x_1)} \cdots T^{(x_n)}$ and $T^{(\lambda)} = I_K$, the identity matrix. Write $\pi(s) = P(S_0 = s)$ for $s \in \mathcal{S}$. We also use $\pi$ for the row vector $(\pi(s_1), \ldots, \pi(s_K))$, so that $\pi T = \pi$.

For $n \geq 0$ and $w \in \mathcal{X}^n$, define the block law starting from state $s_i$ by
\begin{align}\label{block_prob}
    P_n(w \mid s_i) = \mathbf{e}_i T^{(w)} \mathbf{1},
\end{align}
where $\mathbf{e}_i$ is the row vector with $1$ in position $i$ and $0$ elsewhere, and $\mathbf{1}$ is the all-one column vector. This is the probability of emitting $w$ when the process starts in $s_i$. Whenever $\pi(s_i) > 0$, it equals the conditional probability $P(X_1^n = w \mid S_0 = s_i)$. The formula (\ref{block_prob}) also applies to states of zero stationary mass. In particular, $P_0(\lambda \mid s) = 1$ for every state $s$.

The stationary block law is the mixture over the initial states,
\begin{align*}
    P_n(w) = P(X_1^n = w)
    = \sum_{s \in \mathcal{S}} \pi(s) P_n(w \mid s)
    = \pi T^{(w)} \mathbf{1}.
\end{align*}
Thus $X_1^n$ records the symbols emitted during the $n$ successive transitions $S_0 \to S_1 \to \cdots \to S_n$.

At time $0$, the block $X_{-L+1}^0$ records the last $L$ observations. When $X_{-L+1}^0 = w$, we call $w$ the observed word. For each such word with $P_L(w) > 0$, we write $P(s \mid w) = P(S_0 = s \mid X_{-L+1}^0 = w)$ for the posterior probability of the state at the end of the word. The predictive law of the next $R$ symbols is denoted by $P_R(\cdot \mid w) = P(X_1^R \in \cdot \mid X_{-L+1}^0 = w)$. By stationarity, $P_R(v \mid w) = P_{L+R}(wv)/P_L(w)$ for every $v \in \mathcal{X}^R$.

\begin{example}[An edge-emitting HMM]\label{ex:nonunifilar}
    Consider the following model over the binary alphabet $\mathcal{X} = \{0,1\}$. Throughout the diagrams, an edge label $x:p$ means that the transition emits $x$ with probability $p$.
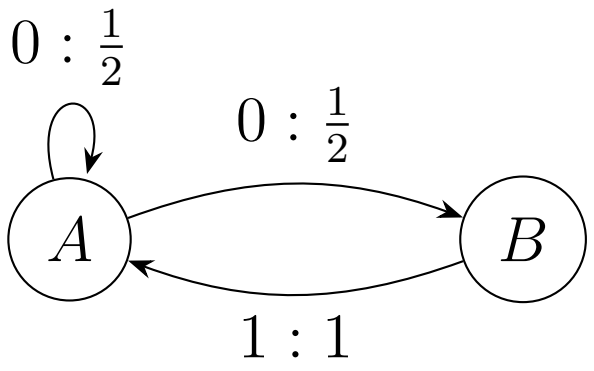
    \begin{center}
        \begin{tikzpicture}[>=Stealth, every state/.style={minimum size=8mm}, every edge/.style={draw,->}]
            \node[state] (A) at (0,0) {$A$};
            \node[state] (B) at (3,0) {$B$};
            \path (A) edge[loop above] node {$0:\frac{1}{2}$} (A)
                      edge[bend left=20] node[above] {$0:\frac{1}{2}$} (B)
                  (B) edge[bend left=20] node[below] {$1:1$} (A);
        \end{tikzpicture}
    \end{center}
    In the state order $(A,B)$, its symbol matrices and stationary distribution are
    \begin{align*}
        T^{(0)} = \begin{pmatrix} \frac{1}{2} & \frac{1}{2} \\ 0 & 0 \end{pmatrix},
        \qquad T^{(1)} = \begin{pmatrix} 0 & 0 \\ 1 & 0 \end{pmatrix},
        \qquad \pi = \left(\frac{2}{3},\frac{1}{3}\right).
    \end{align*}
    Even if the initial state is known to be $A$, observing $0$ does not determine the next state: both $A$ and $B$ remain possible. This is the ambiguity excluded by the unifilarity property in the following subsection.
\end{example}

\subsection{Generator $\epsilon$-machines}
\begin{definition} \label{generator_epsilon}
    A \emph{generator $\epsilon$-machine} is an edge-emitting HMM $(\mathcal{S}, \mathcal{X}, \{T^{(x)}: x\in \mathcal{X} \})$, with the following properties:
    \begin{enumerate}
        \item Strong connectivity (irreducibility): for every pair of states $s_i, s_j \in \mathcal{S}$, there exists $n\geq 1$ such that
        \begin{align*}
            (T^n)_{ij}>0, \qquad \text{where } T=\sum_{x\in\mathcal{X}}T^{(x)}.
        \end{align*}

        \item Unifilarity:
        for every state $s_i \in \mathcal{S}$ and symbol $x \in \mathcal{X}$ there is at most one outgoing edge labeled by $x$.
        
        \item Probabilistically distinct states: for every pair of distinct states $s_i, s_j \in \mathcal{S}$, there exist $n \geq 1$ and a word $w \in \mathcal{X}^n$ such that
        \begin{align*}
            P_n(w \mid s_i) \neq P_n(w \mid s_j).
        \end{align*}
    \end{enumerate}
\end{definition}

In the introduction we described the \emph{history $\epsilon$-machine}, which groups infinite pasts that assign the same probability to every future word. Suppose that a process over a finite alphabet is stationary and ergodic, and that finitely many of these classes have positive probability and together have probability one. Travers and Crutchfield show that the history $\epsilon$-machine is then a generator $\epsilon$-machine for the same process~\cite[Theorem~2]{Travers_Crutchfield_2025}. Conversely, if we start with a finite generator $\epsilon$-machine and apply the history construction to its stationary observable process, we recover the original machine up to a relabeling of its states~\cite[Theorem~1]{Travers_Crutchfield_2025}. We use the generator description throughout the rest of the paper.

Finiteness of $\mathcal{S}$ and irreducibility guarantee existence of the unique stationary distribution $\pi = \pi T$, with $\pi(s) > 0$ for every $s \in \mathcal{S}$. The corresponding stationary joint law is ergodic, even when $T$ is periodic.

\begin{example}[Generator $\epsilon$-machines]\label{ex:golden-mean-even}
    Two standard examples are the Golden Mean and Even Process~\cite[Section~VII]{James_Ellison_Crutchfield_2011}.
    \begin{center}
        \begin{minipage}{0.47\linewidth}
            \centering
            \begin{tikzpicture}[>=Stealth, every state/.style={minimum size=8mm}, every edge/.style={draw,->}]
                \node[state] (A) at (0,0) {$A$};
                \node[state] (B) at (2.4,0) {$B$};
                \path (A) edge[loop above] node {$0:\frac{1}{2}$} (A)
                          edge[bend left=20] node[above] {$1:\frac{1}{2}$} (B)
                      (B) edge[bend left=20] node[below] {$0:1$} (A);
            \end{tikzpicture}
            \par\smallskip Golden Mean
        \end{minipage}\hfill
        \begin{minipage}{0.47\linewidth}
            \centering
            \begin{tikzpicture}[>=Stealth, every state/.style={minimum size=8mm}, every edge/.style={draw,->}]
                \node[state] (A) at (0,0) {$A$};
                \node[state] (B) at (2.4,0) {$B$};
                \path (A) edge[loop above] node {$0:\frac{1}{2}$} (A)
                          edge[bend left=20] node[above] {$1:\frac{1}{2}$} (B)
                      (B) edge[bend left=20] node[below] {$1:1$} (A);
            \end{tikzpicture}
            \par\smallskip Even Process
        \end{minipage}
    \end{center}
    Both graphs are strongly connected and unifilar. Their states are probabilistically distinct already at length one. Thus both are generator $\epsilon$-machines. Their hidden transition matrices $T$ coincide, so both have $\pi(A) = \frac{2}{3}$ and $\pi(B) = \frac{1}{3}$.
\end{example}

\begin{remark}
    All three models in Examples~\ref{ex:nonunifilar} and~\ref{ex:golden-mean-even} have the same hidden transition matrix $T$. Nevertheless, the Golden Mean and Even Process have different observable laws, since the word $11$ is admissible only in the latter. More interestingly, the nonunifilar HMM in Example~\ref{ex:nonunifilar} generates exactly the Golden Mean process. Indeed, writing $f(A) = 0$ and $f(B) = 1$, we have $X_t = f(S_{t-1})$ in that HMM and $X_t = f(S_t)$ in the Golden Mean machine. By stationarity, the two observable laws coincide. Thus, even complete knowledge of the observable law cannot distinguish between these two HMMs. Requiring unifilarity and probabilistically distinct states, together with strong connectivity, resolves this ambiguity. By the equivalence result of Travers and Crutchfield~\cite[Theorem~1]{Travers_Crutchfield_2025}, the observable law determines the finite generator $\epsilon$-machine uniquely up to state relabeling.
\end{remark}

An $\epsilon$-machine can be equivalently described in three different representations, each of them used in this paper, whenever it is handy. Definition~\ref{generator_epsilon} provides a set of symbol-labeled matrices $T^{(x)}$. We also index their entries directly by states, writing $T_{s_i s_j}^{(x)} = T_{ij}^{(x)}$. Due to unifilarity, these entries can be factorized as
\begin{align*}
    T_{sr}^{(x)} = e(s,x) \mathbf{1}_{\{\delta(s,x) = r\}},
\end{align*}
where $e: \mathcal{S} \times \mathcal{X} \to [0,1]$ is the emission function, with $e(s,x) = P_1(x \mid s) = P(X_{t+1} = x \mid S_t = s)$. For each state $s$, the function $e(s,\cdot)$ is a probability distribution on $\mathcal{X}$. The deterministic transition map $\delta: \mathcal{S} \times \mathcal{X} \to \mathcal{S}$ satisfies $\delta(S_t, X_{t+1}) = S_{t+1}$ almost surely.

We use the term \emph{admissible} to denote that the machine can produce the indicated symbol, word, or sequence of labeled transitions with positive probability. A symbol $x$ is admissible from a state $s$ if $e(s,x) > 0$. We then also call the pair $(s,x)$ admissible. The \emph{symbol-labeled graph} has vertex set $\mathcal{S}$ and one edge $s \xrightarrow{x} \delta(s,x)$ for each admissible pair $(s,x)$. These are precisely the admissible edges. Values of $\delta$ on the other pairs are immaterial. A finite labeled path is admissible if each of its steps follows an edge of this graph. A word $w$ of length $n$ is admissible from state $s$ if it labels such a path starting at $s$, equivalently if $P_n(w \mid s) > 0$. When no starting state is specified, we call $w$ admissible if it is admissible from at least one state. Since $\pi(s) > 0$ for every state, this is equivalent to $P_n(w) > 0$. Two machines on the same graph have the same admissible words even if they assign different probabilities to the edges.

Finally, for the third representation, define the stationary edge distribution
\begin{align*}
    \Gamma (s, x, r)
    &= P(S_0 = s, X_1 = x, S_1 = r)
    \\ &= \pi(s) T_{sr}^{(x)}
    \\ &= \pi(s) e(s,x) \mathbf{1}_{\{ \delta(s,x) = r\}}.
\end{align*}

The edge distribution determines the machine, since
\begin{align*}
    \pi(s) = \sum_{x \in \mathcal{X}} \sum_{r \in \mathcal{S}} \Gamma(s,x,r),
    \qquad
    T_{sr}^{(x)} = \frac{\Gamma(s,x,r)}{\pi(s)}.
\end{align*}
The denominator is positive by irreducibility.

When comparing two $\epsilon$-machines over the same alphabet $\mathcal{X}$, we write $M_P$ and $M_Q$ for the chosen generators with stationary laws $P$ and $Q$. This notation does not presuppose uniqueness of a generator for a given observable law. Their associated objects carry the corresponding subscripts: $\mathcal{S}_P$, $T_P^{(x)}$, $\pi_P$, $e_P$, $\delta_P$, $\Gamma_P$, and likewise for $Q$. Their block laws are denoted by $P_n$ and $Q_n$, and their laws starting from a state by $P_n(\cdot \mid s)$ and $Q_n(\cdot \mid r)$.

The names of hidden states are arbitrary. A \emph{relabeling} changes these names while preserving the emitted symbols, transition probabilities, and destinations under the same change of names. The natural notion of isomorphism between machines formalizes this operation. We say that $M_P$ and $M_Q$ are \emph{isomorphic}, written $M_P \cong M_Q$, if there is a bijection $f: \mathcal{S}_P \to \mathcal{S}_Q$ such that
\begin{align*}
    e_Q(f(s),x) &= e_P(s,x), \\
    \delta_Q(f(s),x) &= f(\delta_P(s,x)).
\end{align*}
The first identity holds for every $s \in \mathcal{S}_P$ and $x \in \mathcal{X}$, and the second is required only for admissible pairs $(s,x)$. Uniqueness of the stationary distribution then gives $\pi_Q(f(s)) = \pi_P(s)$. Every hidden path has a corresponding path with renamed states, the same emitted word, and the same stationary probability. Summing over paths gives $P_n(w) = Q_n(w)$ for all finite words, so the stationary observable law is unchanged.

\subsection{Measuring distances}
For probability measures $\mu$ and $\nu$ on a common measurable space $(E, \mathcal{A})$, their \emph{total variation distance} is
\begin{align*}
    ||\mu - \nu||_{\operatorname{TV}}
    = \sup_{A \in \mathcal{A}} |\mu(A) - \nu(A)|.
\end{align*}
This is a metric on the space of probability measures on $(E,\mathcal{A})$, and takes values in $[0,1]$. It measures the largest difference between the probabilities assigned to the same event. Distance zero means that the measures coincide, while distance one means that they are mutually singular.
If $E$ is finite and $\mathcal{A} = 2^E$, write $\mu(z) = \mu(\{z\})$ and similarly for $\nu$. Then
\begin{align}\label{tv_finite}
    ||\mu - \nu||_{\operatorname{TV}}
    &= \frac{1}{2} \sum_{z \in E} |\mu(z) - \nu(z)|
    = 1 - \sum_{z \in E} \min\{\mu(z), \nu(z)\}.
\end{align}
The first equality is standard~\cite[Proposition~4.2]{Levin_Peres_2017}. The second follows from $|a-b| = a+b-2\min\{a,b\}$. We use this convention for both stationary edge distributions and block laws.

The following lemma records two elementary bounds used in further sections. Marginalization cannot increase total variation distance, while conditioning may amplify it.

\begin{lemma}\label{lem:tv-marginalization-conditioning}
    For the stationary block laws $P_n$ and $Q_n$, marginalization gives
    \begin{align}\label{eq:tv-marginalization}
        ||P_n - Q_n||_{\operatorname{TV}}
        \leq ||P_N - Q_N||_{\operatorname{TV}},
        \qquad 1 \leq n \leq N.
    \end{align}
    Moreover, if $\mu$ and $\nu$ are probability measures on a common measurable space $(E, \mathcal{A})$, and $B \in \mathcal{A}$ satisfies $\mu(B), \nu(B) > 0$, then
    \begin{align}\label{eq:tv-conditioning}
        ||\mu(\cdot \mid B) - \nu(\cdot \mid B)||_{\operatorname{TV}}
        \leq \frac{||\mu - \nu||_{\operatorname{TV}}}
        {\max\{\mu(B), \nu(B)\}}.
    \end{align}
\end{lemma}

\begin{proof}
    For every $A \subseteq \mathcal{X}^n$, marginalization gives $P_n(A) = P_N(A \times \mathcal{X}^{N-n})$, and likewise for $Q$. Inequality~\eqref{eq:tv-marginalization} follows from the definition of total variation distance. For inequality~\eqref{eq:tv-conditioning}, assume without loss of generality that $\mu(B) \geq \nu(B)$. For every $A \in \mathcal{A}$,
    \begin{align*}
        \mu(A \mid B) - \nu(A \mid B)
        \leq \frac{\mu(A \cap B) - \nu(A \cap B)}{\mu(B)}
        \leq \frac{||\mu - \nu||_{\operatorname{TV}}}{\mu(B)}.
    \end{align*}
    Applying the same bound to $E \setminus A$ controls the opposite difference.
\end{proof}

To compare $\epsilon$-machines, we first put their stationary edge distributions on a common set of labels. If one machine has two states and the other has three, we use three state labels for both distributions. In the edge distribution of the smaller machine, every triple involving the extra label receives probability zero.

In general, set $K = \max\{|\mathcal{S}_P|, |\mathcal{S}_Q|\}$, label the state set of each machine by a subset of $\{1,\ldots,K\}$, and extend $\Gamma_P$ and $\Gamma_Q$ by zero whenever either state label is absent from the respective machine. We then consider every possible matching of the $K$ labels. Write $\mathfrak{S}_K$ for the set of all permutations of $\{1,\ldots,K\}$. For $\sigma \in \mathfrak{S}_K$, put
\begin{align*}
    \Gamma_Q^\sigma(s,x,r) = \Gamma_Q(\sigma(s),x,\sigma(r)).
\end{align*}
Here $\sigma$ matches each label $s$ for $\Gamma_P$ to the label $\sigma(s)$ for $\Gamma_Q$. Keeping the symbol $x$ fixed and minimizing over all such matchings gives
\begin{align} \label{distance_edge}
    d(M_P, M_Q) = 
    \min_{\sigma \in \mathfrak{S}_K}
    ||\Gamma_P - \Gamma_Q^\sigma||_{\operatorname{TV}}.
\end{align}

The value of $d$ does not depend on the initial names of the states and takes values in $[0,1]$. The minimization includes all permutations, even those that do not preserve the graph structure. A missing edge may increase the distance, but does not rule out a matching.

Since $\Gamma(s,x,r) = \pi(s) T_{sr}^{(x)}$, this distance compares the stationary frequencies of labeled transitions. The weighting by $\pi(s)$ gives less influence to transitions from rarely visited states. Without further assumptions, a small value of $d$ need not imply the same graph or even the same number of states: edges or states carrying vanishing stationary mass can disappear. This motivates the regularity conditions imposed in further sections of this paper.

\begin{proposition}
    The function $d$ defined by (\ref{distance_edge}) is a pseudometric on finite-state generator $\epsilon$-machines over $\mathcal{X}$, with $d(M_P,M_Q) = 0$ if and only if $M_P \cong M_Q$. It therefore induces a metric on the quotient space modulo isomorphism.
\end{proposition}

\begin{proof}
    Nonnegativity is immediate. Symmetry follows by replacing $\sigma$ with $\sigma^{-1}$.

    Extending both edge distributions by zero to a larger set of labels preserves $d$. Indeed, every original matching extends to the larger set. Conversely, given a matching on the larger set, keep all pairs matching a state of $M_P$ to a state of $M_Q$ and match the remaining labels arbitrarily. This preserves every positive term in the sum of minima in~\eqref{tv_finite}, so the total variation distance cannot increase.

    We may thus use a common set of labels for three machines. Fix the labels of $M_Q$ and independently choose optimal matchings of $M_P$ and $M_R$ to $M_Q$. With these labels,
    \begin{align*}
        d(M_P,M_R) &\leq ||\Gamma_P - \Gamma_R||_{\operatorname{TV}} \\
        &\leq ||\Gamma_P - \Gamma_Q||_{\operatorname{TV}} + ||\Gamma_Q - \Gamma_R||_{\operatorname{TV}} \\
        &= d(M_P,M_Q) + d(M_Q,M_R).
    \end{align*}

    Isomorphic machines have identical stationary edge distributions after relabeling, so $d(M_P,M_Q) = 0$. Conversely, if $d(M_P,M_Q) = 0$, some relabeling gives $\Gamma_P = \Gamma_Q$. Extending both stationary distributions by zero we obtain $\pi_P = \pi_Q$ by summing over $x$ and $r$. By irreducibility, $\mathcal{S}_P = \mathcal{S}_Q = \{s : \pi_P(s) > 0\}$. The identity $T_{sr}^{(x)} = \Gamma(s,x,r)/\pi(s)$ then gives $M_P \cong M_Q$.
\end{proof}

\begin{example}\label{ex:relabeling-distance}
    Consider two Golden Mean machines with parameters $p,q \in (0,1)$, drawn with opposite state names:
    \begin{center}
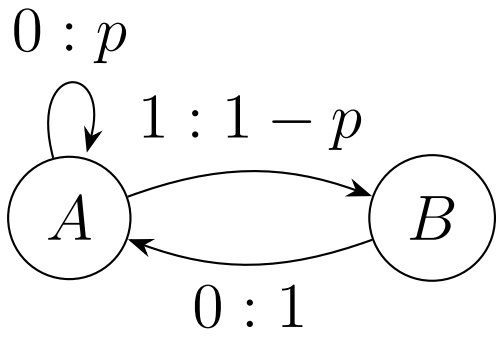
        \begin{minipage}{0.47\linewidth}
            \centering
            \begin{tikzpicture}[>=Stealth, every state/.style={minimum size=8mm}, every edge/.style={draw,->}]
                \node[state] (A) at (0,0) {$A$};
                \node[state] (B) at (2.4,0) {$B$};
                \path (A) edge[loop above] node {$0:p$} (A)
                          edge[bend left=20] node[above] {$1:1-p$} (B)
                      (B) edge[bend left=20] node[below] {$0:1$} (A);
            \end{tikzpicture}
            \par\smallskip $M_P$
        \end{minipage}\hfill
        \begin{minipage}{0.47\linewidth}
            
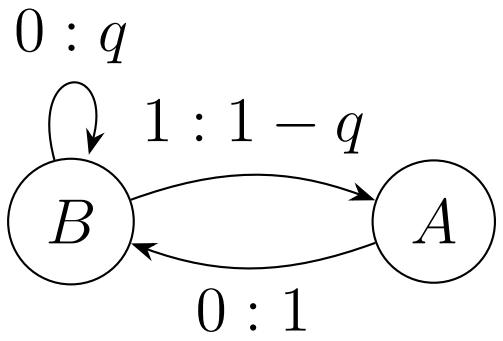
\centering
            \begin{tikzpicture}[>=Stealth, every state/.style={minimum size=8mm}, every edge/.style={draw,->}]
                \node[state] (B) at (0,0) {$B$};
                \node[state] (A) at (2.4,0) {$A$};
                \path (B) edge[loop above] node {$0:q$} (B)
                          edge[bend left=20] node[above] {$1:1-q$} (A)
                      (A) edge[bend left=20] node[below] {$0:1$} (B);
            \end{tikzpicture}
            \par\smallskip $M_Q$
        \end{minipage}
    \end{center}
    If $p = q$, the bijection $f(A) = B$, $f(B) = A$ is an isomorphism. Under the original labels the two edge distributions assign positive probability to different triples. Matching the states by $f$ makes the distributions identical, so $d(M_P,M_Q) = 0$.

    Now take $p = \frac{1}{2}$ and $q = \frac{1}{3}$. In the first machine, $\pi_P(A) = \frac{1}{2-p}$ and $\pi_P(B) = \frac{1-p}{2-p}$. In the second, $\pi_Q(B) = \frac{1}{2-q}$ and $\pi_Q(A) = \frac{1-q}{2-q}$. Let $\sigma$ exchange $A$ and $B$. The aligned edge weights are
    \begin{center}
        \renewcommand{\arraystretch}{1.5}
        \begin{tabular}{c|cc}
            $(s,x,r)$ & $\Gamma_P(s,x,r)$ & $\Gamma_Q^\sigma(s,x,r)$ \\
            \hline
            $(A,0,A)$ & $\frac{1}{3}$ & $\frac{1}{5}$ \\
            $(A,1,B)$ & $\frac{1}{3}$ & $\frac{2}{5}$ \\
            $(B,0,A)$ & $\frac{1}{3}$ & $\frac{2}{5}$
        \end{tabular}
    \end{center}
    All other entries vanish. Thus
    \begin{align*}
        ||\Gamma_P - \Gamma_Q^\sigma||_{\operatorname{TV}}
        = \frac{1}{2}\left(\left|\frac{1}{3} - \frac{1}{5}\right|
        + 2\left|\frac{1}{3} - \frac{2}{5}\right|\right)
        = \frac{2}{15}.
    \end{align*}
    The identity matching instead compares disjoint supports and gives distance $1$. These are the only two permutations, so $d(M_P,M_Q) = \frac{2}{15}$.

    To illustrate unequal state counts, compare $M_P$ with the one-state machine that always emits $0$:
    
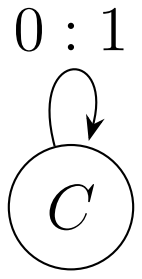
\begin{center}
        \begin{tikzpicture}[>=Stealth, every state/.style={minimum size=8mm}, every edge/.style={draw,->}]
            \node[state] (C) at (0,0) {$C$};
            \path (C) edge[loop above] node {$0:1$} (C);
        \end{tikzpicture}
    \end{center}
    Its only nonzero edge weight is $1$. Matching $C$ to $A$ gives common edge mass $\frac{1}{3}$, whereas matching it to $B$ gives none. The larger shared mass therefore gives the distance $1 - \frac{1}{3} = \frac{2}{3}$.
\end{example}

\subsection{Identifiability, stability and estimation}
Let $\Theta$ be a nonempty class of generator $\epsilon$-machines modulo isomorphism. For a fixed length $N \geq 1$, define the observation map $\Psi_N$ by
\begin{align}
    \Psi_N(M) = \left(P_N(w)\right)_{w \in \mathcal{X}^N},
\end{align}
where $P$ is the stationary law generated by $M \in \Theta$. The map takes values in the $|\mathcal{X}|^N-1$-dimensional probability simplex
\begin{align*}
    \mathcal{Z}_N = \lbrace
    z \in [0,1]^{|\mathcal{X}|^N}: \sum_{w \in \mathcal{X}^N} z_w = 1
    \rbrace.
\end{align*}
Equipped with the total variation distance, $\mathcal{Z}_N$ is a compact metric space and hence Hausdorff. Probabilities of shorter words can be obtained by marginalization,
\begin{align*}
    P_n(u) = \sum_{v \in \mathcal{X}^{N-n}} P_N(uv),
    \qquad 0 \leq n < N,\quad u \in \mathcal{X}^n.
\end{align*}

The three problems considered in this paper can now be formulated in terms of the map $\Psi_N$ and the machine metric $d$.

\paragraph{Identifiability.}
We ask whether the observable block law determines the machine up to isomorphism. We say that $\Theta$ is identifiable from horizon $N$ if, for every $M_P, M_Q \in \Theta$,
\begin{align*}
    \Psi_N(M_P) = \Psi_N(M_Q)
    \implies M_P \cong M_Q.
\end{align*}
Equivalently, $\Psi_N$ is injective on $\Theta$, so its inverse $\Psi_N^{-1}: \Psi_N(\Theta) \to \Theta$ exists. This question concerns exactly known block probabilities. We seek a finite horizon $N$ valid throughout a specified class $\Theta$.

Paz's finite equivalence bound~\cite{Paz_1971}, combined with uniqueness of the finite generator $\epsilon$-machine up to isomorphism~\cite{Travers_Crutchfield_2025}, gives the following result.

\begin{theorem}\label{thm:finite-state-identifiability}
    Let $M_P$ and $M_Q$ be finite-state generator $\epsilon$-machines over $\mathcal{X}$, with $r$ and $s$ states, respectively. If their block laws agree at some length $N \geq r+s-1$, then they generate the same stationary observable law and are isomorphic. That is,
    \begin{align*}
        \Psi_N(M_P) = \Psi_N(M_Q)
        \implies M_P \cong M_Q.
    \end{align*}
\end{theorem}

Thus every pair of nonisomorphic finite-state generator $\epsilon$-machines is distinguished by a finite block law, with a sufficient horizon depending on both state counts. In particular, the class of machines with at most $K$ states is identifiable from the common horizon $2K-1$. This theorem provides a general benchmark for the structural horizons studied below.

\paragraph{Stability.}
We ask whether the inverse $\Psi_N^{-1}$ is continuous when block laws are compared in total variation and machines are compared in $d$. A uniform quantitative form is a bound, valid for every $M_P, M_Q \in \Theta$,
\begin{align*}
    d(M_P, M_Q)
    \leq \omega\bigl(||\Psi_N(M_P) - \Psi_N(M_Q)||_{\operatorname{TV}}\bigr),
\end{align*}
where $\omega: [0,1] \to [0,\infty)$ is nondecreasing, $\omega(0) = 0$, and $\lim_{t\to 0}\omega(t) \to 0$. Such a function is called a \emph{modulus of continuity}. A Lipschitz bound corresponds to $\omega(t) = Ct$ for a finite constant $C$. We seek explicit bounds and determine how they depend on the regularity conditions defining $\Theta$.

\paragraph{Consistent estimation.}
We consider recovery from a single observed sample $X_1^n$ generated by an unknown machine $M_0 \in \Theta$. An estimation rule is a measurable map $f_n: \mathcal{X}^n \to \Theta$. The estimator $\widehat{M}_n = f_n(X_1^n)$ is \emph{strongly pointwise consistent} if, for every $M_0 \in \Theta$ with stationary law $P$,
\begin{align*}
    d(\widehat{M}_n, M_0) \longrightarrow 0
    \quad P\text{-almost surely as } n \to \infty.
\end{align*}

Identifiability from the full observable law is necessary for consistent estimation over a model class. If two nonisomorphic machines generated the same observable law, an estimator based on observations would have the same distribution under both models and could not converge to both distinct machines. Theorem~\ref{thm:finite-state-identifiability} establishes this necessary identifiability condition throughout the finite-state class. Existence of a single estimator consistent over that entire class requires a separate argument that handles unknown state count and regularity conditions.

For a fixed horizon $N$ and $n \geq N$, define the empirical block distribution by
\begin{align}\label{eq:empirical-block-distribution}
    \widehat{z}_n(w)
    = \frac{1}{n-N+1} \sum_{t=1}^{n-N+1}
    \mathbf{1}_{\{X_t^{t+N-1} = w\}},
    \qquad w \in \mathcal{X}^N.
\end{align}
For each $w \in \mathcal{X}^N$, applying the pointwise ergodic theorem~\cite[Theorem~8.1]{Gray_2009} to the indicator of the cylinder $\{X_1^N = w\}$ gives $\widehat{z}_n(w) \to P_N(w)$ almost surely. Since $\mathcal{X}^N$ is finite, it follows that $||\widehat{z}_n - \Psi_N(M_0)||_{\operatorname{TV}} \to 0$ almost surely.

In the following diagram, $\widehat{z}_n$ also denotes the map from a sample $x_1^n \in \mathcal{X}^n$ to its empirical block distribution in the simplex $\mathcal{Z}_N$:
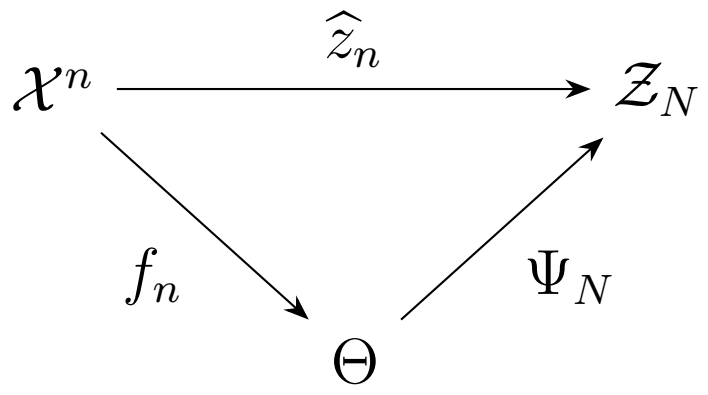
\begin{center}
    \begin{tikzpicture}[>=Stealth]
        \node (samples) at (0,1.8) {$\mathcal{X}^n$};
        \node (blocks) at (4,1.8) {$\mathcal{Z}_N$};
        \node (machines) at (2,0) {$\Theta$};
        \path[->]
            (samples) edge node[above] {$\widehat{z}_n$} (blocks)
            (samples) edge node[below left] {$f_n$} (machines)
            (machines) edge node[below right] {$\Psi_N$} (blocks);
    \end{tikzpicture}
\end{center}
The direct route gives the empirical vector $\widehat{z}_n(x_1^n)$, while the route through $\Theta$ gives the block law $\Psi_N(f_n(x_1^n))$ of the estimated machine. The diagram need not commute, even for an exact minimizer: the empirical vector need not belong to $\Psi_N(\Theta)$, so the inverse cannot always be applied directly. Minimum-distance estimation chooses $f_n(x_1^n)$ so that these two vectors are as close as possible in total variation.

On a compact class $\Theta$ with continuous $\Psi_N$, we can choose a minimum-distance estimator satisfying
\begin{align}\label{eq:minimum-distance}
    \widehat{M}_n \in \operatorname*{arg\,min}_{M \in \Theta}
    ||\Psi_N(M) - \widehat{z}_n||_{\operatorname{TV}}.
\end{align}
The minimum is attained by compactness and continuity. For each $n$, fix one minimizer for every sample in the finite set $\mathcal{X}^n$. The resulting map into $\Theta$, equipped with its Borel sigma field, is measurable. If $\Psi_N$ is injective with continuous inverse, convergence of empirical block probabilities then gives strong pointwise consistency of this estimator on $\Theta$.

To allow for numerical optimization, we can also use an approximate minimum-distance estimator satisfying
\begin{align}\label{eq:approximate-minimum-distance}
    ||\Psi_N(\widehat{M}_n) - \widehat{z}_n||_{\operatorname{TV}}
    \leq \inf_{M \in \Theta} ||\Psi_N(M) - \widehat{z}_n||_{\operatorname{TV}} + \eta_n,
\end{align}
where $\eta_n > 0$ is a deterministic sequence tending to zero. The tolerance $\eta_n$ bounds the error in the objective relative to its global infimum. Every exact minimizer satisfies this inequality for any positive tolerance. The same consistency conclusion holds for approximate minimizers when $\eta_n \to 0$, as shown in Section~\ref{sec:estimation}.

\section{Exactly synchronizable $\epsilon$-machines}\label{sec:exact}
\subsection{Synchronization and structural identifiability}
\begin{definition}
    An admissible word $w \in \mathcal{X}^n$ \emph{synchronizes to} a state $s$ if
    \begin{align*}
        P(S_n = s \mid X_1^n = w) = 1.
    \end{align*}
    Equivalently, every admissible path labeled by $w$ ends at $s$. A machine is \emph{exactly synchronizable}, or \emph{exact}, if it has a finite synchronizing word. Otherwise, we call the machine \emph{nonexact}.
\end{definition}

For an exact machine, strong connectivity ensures that every state has a synchronizing word: start with any synchronizing word and append the labels of a path from its target state to the desired state. Unifilarity ensures that synchronization is preserved as further symbols are observed. If $w$ synchronizes to $s$ and $x$ is admissible from $s$, then $wx$ synchronizes to $\delta(s,x)$. Once the current state is known, each subsequent observation determines the next state uniquely.

Travers and Crutchfield~\cite{Travers_Crutchfield_2011a,Travers_Crutchfield_2011b} showed that every finite-state generator $\epsilon$-machine is \emph{asymptotically synchronizable}: the observer becomes increasingly certain of the current state, with $\lim_{n\to \infty}\max_{s \in \mathcal{S}} P(S_n = s \mid X_1^n) = 1$ almost surely. Exact machines form a proper subclass, since some machines have no finite synchronizing word.

\begin{example}[Exact and asymptotic synchronization]\label{ex:alternating-biased-coin}
    The Golden Mean and Even Process machines in Example~\ref{ex:golden-mean-even} are exact: in both, observing $0$ determines that the current state is $A$. The word $01$ then synchronizes to $B$.

    In the \emph{Alternating Biased Coin (ABC) process}, we toss two coins in turn and record each outcome as $0$ or $1$~\cite[Section~II.2]{Travers_Crutchfield_2011b}. The probabilities of $1$ are $p$ for the first coin and $q$ for the second, with $p,q \in (0,1)$ and $p \neq q$. Each state in the diagram specifies which coin is tossed next.
    
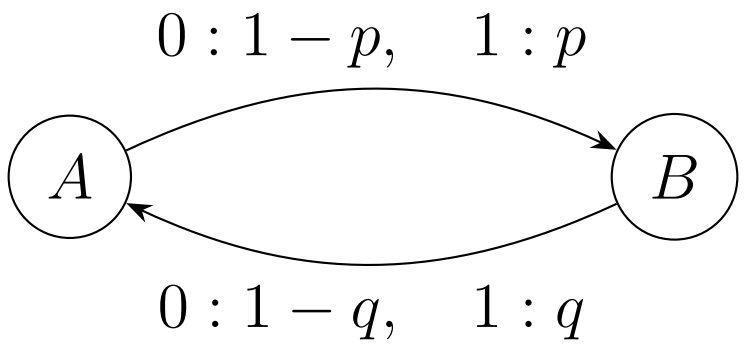
\begin{center}
        \begin{tikzpicture}[>=Stealth, every state/.style={minimum size=8mm}, every edge/.style={draw,->}]
            \node[state] (A) at (0,0) {$A$};
            \node[state] (B) at (4,0) {$B$};
            \path (A) edge[bend left=25] node[above] {$0:1-p,\quad 1:p$} (B)
                  (B) edge[bend left=25] node[below] {$0:1-q,\quad 1:q$} (A);
        \end{tikzpicture}
    \end{center}
    The graph is strongly connected and unifilar, and $p \neq q$ makes the states probabilistically distinct. The stationary distribution is $\pi(A) = \pi(B) = \frac{1}{2}$, corresponding to an equal chance of starting with either coin.

    Every finite word $w\in \{0,1\}^*$ has positive probability from either initial state, and the two possible paths always end in different states. Hence no finite word synchronizes the machine. However, conditional on which coin is tossed first, the frequencies of ones at odd and even observation times converge almost surely to $p$ and $q$, in the corresponding order. Because $p \neq q$, these two limiting frequencies reveal which coin was used first. Since the coins alternate, this also identifies the current state. As the observed sequence grows, the conditional probability assigned to the true current state tends to one almost surely. Exact certainty is never attained after finitely many observations.
\end{example}

For an exact machine $M$, define the \emph{target synchronization radius} and the \emph{predictive separation radius} by
\begin{align*}
    L_{\mathrm{tar}}(M)
    &= \max_{s \in \mathcal{S}} \min\{|w|: w \text{ synchronizes to } s\}, \\
    L_{\mathrm{sep}}(M)
    &= \max_{s \neq r} \min\{n \geq 1: P_n(\cdot \mid s) \neq P_n(\cdot \mid r)\}.
\end{align*}
The first bounds the length of a shortest synchronizing word for each target state. The second measures how far into the future one must look to distinguish every pair of states. Both radii are finite. For a machine with one state, both are set to zero. The predictive separation radius is also well defined and finite for nonexact $\epsilon$-machines. For example, the machine generating the ABC process has $L_{\mathrm{sep}}=1$, although $L_{\mathrm{tar}}$ is undefined.

\begin{theorem}[\cite{wieczynski2026}]\label{thm:structural-identifiability}
    Let $M_P$ and $M_Q$ be exact finite-state generator $\epsilon$-machines over $\mathcal{X}$. Set $a = L_{\mathrm{tar}}(M_P)$, $b = L_{\mathrm{tar}}(M_Q)$, and $\mathrm{d} = \max\{L_{\mathrm{sep}}(M_P), L_{\mathrm{sep}}(M_Q)\}$. If $\Psi_N(M_P) = \Psi_N(M_Q)$ for some $N \geq a+b+\mathrm{d}+1$, then $M_P \cong M_Q$.
\end{theorem}

\begin{corollary}\label{cor:bounded-radii-identifiability}
    Let $A,D$ be nonnegative integers. The class of exact machines satisfying $L_{\mathrm{tar}}(M) \leq A$ and $L_{\mathrm{sep}}(M) \leq D$ is identifiable from the common horizon $2A+D+1$.
\end{corollary}

\begin{example}[Binary context machines]\label{ex:binary-context-machine}
    Fix $m \geq 2$. Let the states be the binary words $u = u_1 \cdots u_m \in \{0,1\}^m$, with update $\delta(u,x) = u_2 \cdots u_m x$ and pairwise distinct emission probabilities $e(u,1) = p_u \in (0,1)$, $e(u,0) = 1-p_u$. Each state records the last $m$ symbols, so this exact machine has $2^m$ states, $L_{\mathrm{tar}} = m$, and $L_{\mathrm{sep}} = 1$. For two machines in this family, the structural sufficient horizon from Theorem~\ref{thm:structural-identifiability} is $2m+2$, while the classical state-count identifiability horizon from Theorem~\ref{thm:finite-state-identifiability} gives $2^{m+1}-1$.
\end{example}

\subsection{Regular classes and qualitative stability}
\begin{definition}\label{def:regular-class}
    Fix integers $K \geq 1$, $A \geq 0$, $D \geq 1$ and constants $0 < \xi,\gamma,\pi_{\operatorname{min}} \leq 1$. The class $\Theta_{\text{ex}} = \Theta_{\text{ex}}(K,A,D,\xi,\gamma,\pi_{\operatorname{min}})$ consists of exact finite-state generator $\epsilon$-machines modulo isomorphism satisfying
    \begin{align*}
        1 \leq |\mathcal{S}| &\leq K, \\
        L_{\mathrm{tar}}(M) &\leq A, \\
        \pi(s) &\geq \pi_{\operatorname{min}}
        \quad \text{for all } s \in \mathcal{S}, \\
        e(s,x) &\in \{0\} \cup [\xi,1]
        \quad \text{for all } s \in \mathcal{S},\ x \in \mathcal{X}, \\
        ||P_D(\cdot \mid s) - P_D(\cdot \mid r)||_{\operatorname{TV}} &\geq \gamma
        \quad \text{for all distinct } s,r \in \mathcal{S}.
    \end{align*}
\end{definition}

Here $K$ bounds the number of states, $A$ bounds the lengths of words needed to synchronize to each state, and $D$ fixes the length of futures used to distinguish states. The margin $\xi$ keeps positive edges from disappearing, while $\gamma$ keeps distinct predictive states from merging. In particular, the last condition implies $L_{\mathrm{sep}}(M) \leq D$ and is vacuous for a machine with one state.

The parameter $\pi_{\operatorname{min}}$ keeps stationary state masses away from zero. The other assumptions already imply $\pi(s) \geq \xi^{K-1}/K$, so a natural choice is $\pi_{\operatorname{min}} = \xi^{K-1}/K$. This general bound can be overly pessimistic in many cases. Keeping $\pi_{\operatorname{min}}$ as a separate parameter allows a larger lower bound to be used when available, improving the stability estimates below.

Before deriving explicit stability bounds, we first ask how much can be deduced from identifiability and compactness alone. The following proposition establishes qualitative stability and provides the compactness and continuity properties needed later to guarantee the existence of minimum-distance estimators.

\begin{proposition}\label{prop:regular-class-stability}
    Suppose that $\Theta_{\text{ex}}$ is nonempty. Then the following statements hold:
    \begin{enumerate}
        \item The class $\Theta_{\text{ex}}$ is compact in the metric $d$.
        \item For every $N \geq 1$ the map $\Psi_N: \Theta_{\text{ex}} \to \mathcal{Z}_N$ is continuous.
        \item For $N = 2A+D+1$, the inverse $\Psi_N^{-1}: \Psi_N(\Theta_{\text{ex}}) \to \Theta_{\text{ex}}$ exists and is uniformly continuous  (with total variation metric on $\Psi_N(\Theta_{\text{ex}})$ and $d$ metric on $\Theta_{\text{ex}}$).
    \end{enumerate}
\end{proposition}

\paragraph{Proof idea.}
There are only finitely many unifilar graphs with at most $K$ states, up to state relabeling. On each strongly connected graph with $L_{\mathrm{tar}} \leq A$, the lower bound $\xi$ prevents edges from disappearing in the limit. The stationary mass bounds and predictive separation inequalities are preserved by continuity. Thus the emission vectors satisfying the regularity conditions form a closed and bounded set, hence a compact one. Since the stationary edge distribution depends continuously on these vectors, taking the finite union over graphs gives compactness in $d$.

Continuity of $\Psi_N$ relies on a simple observation. Every edge carries stationary probability at least $\pi_{\operatorname{min}}\xi$, so two machines at distance less than $\pi_{\operatorname{min}}\xi$ must have the same graph up to state relabeling. On this common graph, the stationary masses and emission probabilities can be recovered continuously from the stationary edge distribution, and so can all word probabilities of any fixed length $N$.

Finally, Corollary~\ref{cor:bounded-radii-identifiability} makes $\Psi_N$ injective at $N = 2A+D+1$. A continuous bijection from a compact space onto its image in a Hausdorff space has a continuous inverse. Since the image is compact, this inverse is uniformly continuous. See Appendix~\ref{proof:regular-class-stability} for the full proof. In the following subsections we derive explicit Lipschitz bounds.

\subsection{Stability on a known graph}
Knowing the graph means knowing the number of states, which symbols are admissible from each state, and where they lead. The emission probabilities remain unknown. This additional information reduces the sufficient identifiability horizon from $2A+D+1$ to $A+1$.

Recall that irreducibility ensures a unique stationary distribution $\pi$, determined by $\pi T = \pi$ and $\sum_{s \in \mathcal{S}} \pi(s) = 1$. For stability, we need quantitative bounds on how $\pi$ changes when emission probabilities vary on a fixed graph. The following theorem~\cite[Theorem~1.1]{Pitman_Tang_2018} provides an explicit formula suited to deriving these bounds.

\begin{theorem}[Markov chain tree theorem]\label{thm:markov-chain-tree}
    Let $T$ be an irreducible stochastic matrix on the finite state set $\mathcal{S}$. For each $s \in \mathcal{S}$, let $\mathcal{T}_s$ be the set of directed spanning trees pointing toward $s$, using edges $(u,v)$ with $T_{uv} > 0$. Each such tree includes every state, has one outgoing edge from each state other than $s$, and has no outgoing edge from $s$. Following its edges from any state eventually reaches $s$. Regard a tree $g$ as its set of directed edges. Then the unique stationary distribution is
    \begin{align*}
        \pi(s)
        = \frac{\displaystyle\sum_{g \in \mathcal{T}_s}
            \prod_{(u,v) \in g} T_{uv}}
            {\displaystyle\sum_{r \in \mathcal{S}}
            \sum_{g \in \mathcal{T}_r}
            \prod_{(u,v) \in g} T_{uv}},
        \qquad s \in \mathcal{S}.
    \end{align*}
    For a single state, the tree has no edges and its empty product is $1$.
\end{theorem}

The formula expresses the stationary mass of a state as the total weight of all trees leading to it, divided by the total weight for all roots. It makes the dependence of $\pi$ on transition probabilities explicit through finite sums of products. For exact machines on a known graph, synchronization expresses $e(s,x)$ through observable word probabilities. Substituting these expressions into the tree formula and then into $\Gamma(s,x,r) = \pi(s) e(s,x) \mathbf{1}_{\{\delta(s,x) = r\}}$ gives a direct reconstruction of edge weights. We can then bound their errors together, without separately estimating the error in $\pi$. For nonexact machines, the same tree representation controls changes in stationary masses and posterior state probabilities as emissions vary on a fixed graph.

\begin{theorem}\label{thm:known-graph-stability}
    Let $M_P$ and $M_Q$ be exact finite-state generator $\epsilon$-machines on the same graph, with a common identification of states. Suppose that the target synchronization radius is at most an integer $A \geq 0$, every positive emission in either machine is at least $\xi > 0$, and every stationary state mass is at least $\pi_{\operatorname{min}} > 0$. Then
    \begin{align*}
        d(M_P, M_Q)
        \leq \frac{||\Psi_{A+1}(M_P) - \Psi_{A+1}(M_Q)||_{\operatorname{TV}}}
        {2\pi_{\operatorname{min}} \xi^{A+1}}.
    \end{align*}
    Consequently, $\Psi_{A+1}$ is injective on this class modulo isomorphism and has a Lipschitz continuous inverse. No uniform predictive separation bound is required.
\end{theorem}

\paragraph{Proof idea.}
For each state $s$, the common graph admits a word $u_s$ of length at most $A$ that synchronizes both machines to $s$. By extending these words on the left, we may assume that they all have length $A$. We can then recover the emission probabilities from the block law using $e_P(s,x) = P_{A+1}(u_sx)/P_A(u_s)$, and likewise for $Q$.

Substituting these expressions into Theorem~\ref{thm:markov-chain-tree} reveals a useful cancellation. Each spanning tree rooted at $s$ contains exactly one outgoing edge from every state $r \neq s$. Its weight therefore has denominator $\prod_{r \neq s} P_A(u_r)$. Multiplication by $e_P(s,x)$ supplies the missing denominator $P_A(u_s)$. All resulting terms now have the same denominator, which cancels upon normalization. After expanding the products, each term contains exactly one selected word probability from each state.

If we vary just one of these probabilities, the reconstructed probability of any set of edges becomes a ratio of two affine functions. Its derivative admits a simple bound controlled by the probability being varied. Finally, the words $u_sx$ are distinct, so their errors can be summed using the total variation distance between the observable block laws. See Appendix~\ref{proof:known-graph-stability} for the full proof.

\subsection{Stability and recovery of an unknown graph}
When the graph is unknown, the two machines may initially have different numbers of states and different labeled edges. On the regular class, a sufficiently small discrepancy between block laws forces their graphs to agree up to state relabeling.

\begin{theorem}\label{thm:unknown-graph-stability}
    Let $\Theta_{\text{ex}}$ be the nonempty exact regular class from Definition~\ref{def:regular-class}. Set $N = 2A+D+1$ and
    \begin{align*}
        \tau = \frac{\pi_{\operatorname{min}} \xi^{2A+1}\gamma}{1+\xi},
        \qquad C = \frac{1}{2\pi_{\operatorname{min}} \xi^{A+1}}.
    \end{align*}
    For $M_P, M_Q \in \Theta_{\text{ex}}$, put $\varepsilon = ||\Psi_N(M_P) - \Psi_N(M_Q)||_{\operatorname{TV}}$. If $\varepsilon < \tau$, then the machines have the same number of states and there is a unique bijection $f: \mathcal{S}_P \to \mathcal{S}_Q$ satisfying
    \begin{align*}
        e_P(s,x) > 0
        &\iff e_Q(f(s),x) > 0, \\
        \delta_Q(f(s),x)
        &= f(\delta_P(s,x))
        \quad \text{for every admissible pair } (s,x).
    \end{align*}
    Under the same condition,
    \begin{align*}
        d(M_P, M_Q)
        \leq C ||\Psi_{A+1}(M_P) - \Psi_{A+1}(M_Q)||_{\operatorname{TV}}
        \leq C\varepsilon.
    \end{align*}
    For every pair $M_P, M_Q \in \Theta_{\text{ex}}$, the global bound is
    \begin{align}\label{eq:global-Lipschitz-exact}
        d(M_P, M_Q)
        \leq \min\{1,\ \max\{C,\tau^{-1}\}\varepsilon\}.
    \end{align}
\end{theorem}

\paragraph{Proof idea.}
Suppose that the block laws at length $2A+D+1$ differ by less than $\tau$ in total variation. We first show that the two machines have the same set of admissible words of length at most $2A+1$. Indeed, every such word has probability at least $\pi_{\operatorname{min}} \xi^{2A+1}$. A word admissible in only one machine would imply a discrepancy exceeding $\tau$.

This common set of admissible words allows us to construct words that synchronize both machines simultaneously. Choose a word $u$ synchronizing the first machine to a prescribed state. In the second machine, choose a state from which $u$ is admissible and a word $v$ synchronizing to that state. Both words can be chosen to have length at most $A$. The concatenation $vu$ is admissible in both machines and synchronizes each of them. In the first machine, the suffix $u$ determines the final state. In the second, the prefix $v$ determines the intermediate state, from which unifilarity determines the final state after observing $u$.

Repeating this construction for every state of either machine gives each state a candidate partner in the other machine. Closeness of the observable block laws implies closeness of the predictions from paired states. Predictive separation by $\gamma$ then ensures that each state has exactly one partner. To verify that this matching preserves the labeled transitions, we append one admissible symbol to a simultaneous synchronizing word and compare the predictions of the following $D$ symbols. This explains the observation horizon $2A+D+1$.

Once the graphs are matched, Theorem~\ref{thm:known-graph-stability} bounds the error in the stationary edge probabilities using the block laws at the shorter horizon $A+1$. Finally, combining this local estimate with the universal bound $d \leq 1$ for pairs whose block laws differ by at least $\tau$ gives the global Lipschitz bound~\eqref{eq:global-Lipschitz-exact}. See Appendix~\ref{proof:unknown-graph-stability} for the full proof.

\subsection{Sharper bounds on a small class}
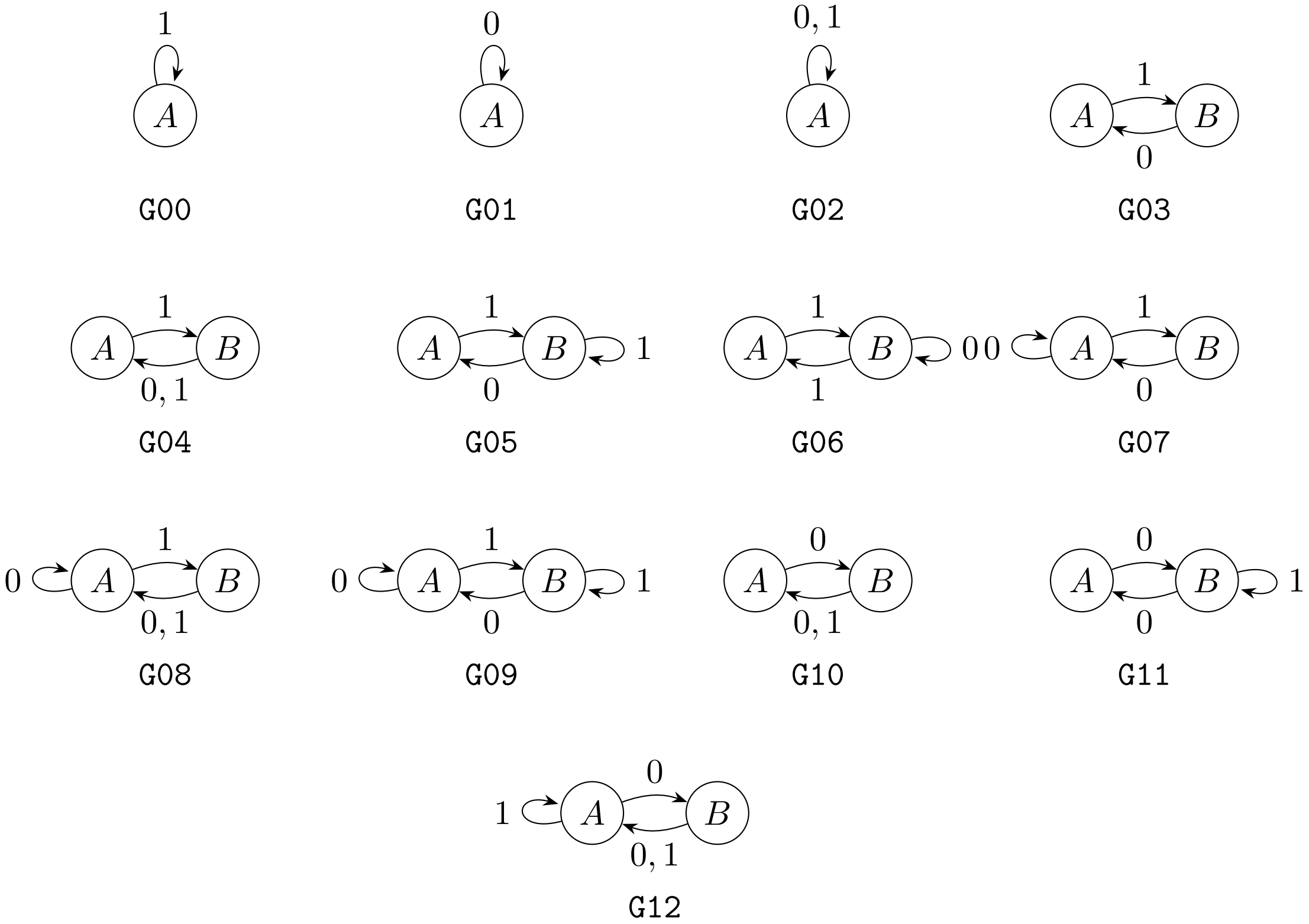
\begin{figure}[h]
    \centering
    \begin{tikzpicture}[>=Stealth, every state/.style={minimum size=7mm, inner sep=1pt},
        every edge/.style={draw,->}, font=\small]
        \begin{scope}[xshift=0cm, yshift=0cm]
            \node[state] (A) at (0.7,0) {$A$};
            \path (A) edge[loop above] node {$1$} (A);
            \node at (0.7,-1.05) {\texttt{G00}};
        \end{scope}
        \begin{scope}[xshift=3.65cm, yshift=0cm]
            \node[state] (A) at (0.7,0) {$A$};
            \path (A) edge[loop above] node {$0$} (A);
            \node at (0.7,-1.05) {\texttt{G01}};
        \end{scope}
        \begin{scope}[xshift=7.3cm, yshift=0cm]
            \node[state] (A) at (0.7,0) {$A$};
            \path (A) edge[loop above] node {$0,1$} (A);
            \node at (0.7,-1.05) {\texttt{G02}};
        \end{scope}
        \begin{scope}[xshift=10.95cm, yshift=0cm]
            \node[state] (A) at (0,0) {$A$};
            \node[state] (B) at (1.4,0) {$B$};
            \path (A) edge[bend left=20] node[above] {$1$} (B);
            \path (B) edge[bend left=20] node[below] {$0$} (A);
            \node at (0.7,-1.05) {\texttt{G03}};
        \end{scope}
        \begin{scope}[xshift=0cm, yshift=-2.6cm]
            \node[state] (A) at (0,0) {$A$};
            \node[state] (B) at (1.4,0) {$B$};
            \path (A) edge[bend left=20] node[above] {$1$} (B);
            \path (B) edge[bend left=20] node[below] {$0,1$} (A);
            \node at (0.7,-1.05) {\texttt{G04}};
        \end{scope}
        \begin{scope}[xshift=3.65cm, yshift=-2.6cm]
            \node[state] (A) at (0,0) {$A$};
            \node[state] (B) at (1.4,0) {$B$};
            \path (A) edge[bend left=20] node[above] {$1$} (B);
            \path (B) edge[bend left=20] node[below] {$0$} (A);
            \path (B) edge[loop right] node {$1$} (B);
            \node at (0.7,-1.05) {\texttt{G05}};
        \end{scope}
        \begin{scope}[xshift=7.3cm, yshift=-2.6cm]
            \node[state] (A) at (0,0) {$A$};
            \node[state] (B) at (1.4,0) {$B$};
            \path (A) edge[bend left=20] node[above] {$1$} (B);
            \path (B) edge[bend left=20] node[below] {$1$} (A);
            \path (B) edge[loop right] node {$0$} (B);
            \node at (0.7,-1.05) {\texttt{G06}};
        \end{scope}
        \begin{scope}[xshift=10.95cm, yshift=-2.6cm]
            \node[state] (A) at (0,0) {$A$};
            \node[state] (B) at (1.4,0) {$B$};
            \path (A) edge[loop left] node {$0$} (A);
            \path (A) edge[bend left=20] node[above] {$1$} (B);
            \path (B) edge[bend left=20] node[below] {$0$} (A);
            \node at (0.7,-1.05) {\texttt{G07}};
        \end{scope}
        \begin{scope}[xshift=0cm, yshift=-5.2cm]
            \node[state] (A) at (0,0) {$A$};
            \node[state] (B) at (1.4,0) {$B$};
            \path (A) edge[loop left] node {$0$} (A);
            \path (A) edge[bend left=20] node[above] {$1$} (B);
            \path (B) edge[bend left=20] node[below] {$0,1$} (A);
            \node at (0.7,-1.05) {\texttt{G08}};
        \end{scope}
        \begin{scope}[xshift=3.65cm, yshift=-5.2cm]
            \node[state] (A) at (0,0) {$A$};
            \node[state] (B) at (1.4,0) {$B$};
            \path (A) edge[loop left] node {$0$} (A);
            \path (A) edge[bend left=20] node[above] {$1$} (B);
            \path (B) edge[bend left=20] node[below] {$0$} (A);
            \path (B) edge[loop right] node {$1$} (B);
            \node at (0.7,-1.05) {\texttt{G09}};
        \end{scope}
        \begin{scope}[xshift=7.3cm, yshift=-5.2cm]
            \node[state] (A) at (0,0) {$A$};
            \node[state] (B) at (1.4,0) {$B$};
            \path (A) edge[bend left=20] node[above] {$0$} (B);
            \path (B) edge[bend left=20] node[below] {$0,1$} (A);
            \node at (0.7,-1.05) {\texttt{G10}};
        \end{scope}
        \begin{scope}[xshift=10.95cm, yshift=-5.2cm]
            \node[state] (A) at (0,0) {$A$};
            \node[state] (B) at (1.4,0) {$B$};
            \path (A) edge[bend left=20] node[above] {$0$} (B);
            \path (B) edge[bend left=20] node[below] {$0$} (A);
            \path (B) edge[loop right] node {$1$} (B);
            \node at (0.7,-1.05) {\texttt{G11}};
        \end{scope}
        \begin{scope}[xshift=5.475cm, yshift=-7.8cm]
            \node[state] (A) at (0,0) {$A$};
            \node[state] (B) at (1.4,0) {$B$};
            \path (A) edge[loop left] node {$1$} (A);
            \path (A) edge[bend left=20] node[above] {$0$} (B);
            \path (B) edge[bend left=20] node[below] {$0,1$} (A);
            \node at (0.7,-1.05) {\texttt{G12}};
        \end{scope}
    \end{tikzpicture}
    \caption{The $13$ possible graph types for binary-alphabet machines in $\Theta_{\text{ex}}(2,2,1,\xi,\gamma,\xi/2)$, subject to feasible emission and separation margins. Edge labels specify emitted symbols. Two symbols on one arrow represent two distinct labeled edges with the same endpoints. Probabilities are omitted.}
    \label{fig:small-class-graphs}
\end{figure}

Consider the class $\Theta_{\text{ex}}(2,2,1,\xi,\gamma,\xi/2)$ over the binary alphabet. Here we use the general stationary mass bound $\pi_{\operatorname{min}} = \xi/2$. Its small number of graph types lets us compare the general stability bound with direct reconstruction formulas. Figure~\ref{fig:small-class-graphs} lists the possible graphs before imposing the numerical margins $\xi$ and $\gamma$.

To obtain this list, first allow every state-symbol pair either to be absent or to point to any state. There are $2^2$ such assignments for one state and $3^4$ for two labeled states, giving $85$ possibilities in total. We discard assignments with no outgoing edge at some state, graphs that are not strongly connected, and graphs without a synchronizing word of length at most two for every target state. This leaves $23$ labeled assignments. Identifying those that differ only by state relabeling leaves $13$ graph types: three with one state and ten with two states. To obtain a member of the regular class, we then choose positive emissions at least $\xi$ and, for two states, require $|e(A,1)-e(B,1)| \geq \gamma$. Particular choices of the margins may exclude some of the displayed graphs\footnote{
For example, \texttt{G08}, \texttt{G09} and \texttt{G12} require $\gamma \leq 1-2 \xi$: both symbols occur from each state, so their emission probabilities lie in $[\xi, 1-\xi]$, limiting how far apart the two emission distributions can be.
}.

\begin{example}\label{ex:small-class-fixed-graph}
    With $K=2$ and $A=2$, we use the general stationary mass bound $\pi_{\operatorname{min}} = \xi/2$. Thus Theorem~\ref{thm:known-graph-stability} gives, for two machines on a common graph,
    \begin{align*}
        d(M_P,M_Q) \leq \xi^{-4} ||P_3-Q_3||_{\operatorname{TV}}.
    \end{align*}
    Direct calculations on the graphs in Figure~\ref{fig:small-class-graphs} give another bound:
    \begin{align}\label{eq:small-class-fixed-graph}
        d(M_P,M_Q) \leq \gamma^{-1} ||P_3-Q_3||_{\operatorname{TV}}.
    \end{align}
    In particular, the factor $\xi^{-4}$ need not describe the actual sensitivity as positive emissions become small. The second bound uses predictive separation, which Theorem~\ref{thm:known-graph-stability} does not require. It is an upper bound, without a claim that its constant is optimal.

    We derive the bound explicitly for \texttt{G08} and then explain how to handle the remaining graphs. Here $0$ sends both states to $A$, while $1$ switches the state. Write $p=e(A,1)$ and $q=e(B,1)$ for a machine with observable law $P$. Its stationary masses and positive edge weights are
    \begin{align*}
        \pi(A) = \frac{1}{1+p}, \quad
        \pi(B) = \frac{p}{1+p},
    \end{align*}
    \begin{align*}
        \bigl(\Gamma(A,0,A),\Gamma(A,1,B),\Gamma(B,0,A),\Gamma(B,1,A)\bigr) = \frac{(1-p,\ p,\ p(1-q),\ pq)}{1+p}.
    \end{align*}
    Stationarity gives $P_2(01)=P_2(10)$, and the two possible paths emitting $11$ give $P_2(11)=pq$. Substituting these identities gives the stationary edge probabilities in terms of block probabilities, as follows.
    \begin{align*}
        \bigl(\Gamma(A,0,A),\Gamma(A,1,B),\Gamma(B,0,A),\Gamma(B,1,A)\bigr) = \frac{\bigl(P_2(00),\ P_2(10),\ P_3(010),\ P_3(011)\bigr)}{1-P_2(11)}.
    \end{align*}
    This formula has a simple probabilistic interpretation. The four numerator events are $00*$, $10*$, $010$, and $011$, where $*$ denotes either symbol. They partition the event $X_1X_2 \ne 11$. Condition the three-symbol law on this event and group the words into these four categories. The resulting probabilities are precisely the four edge weights.

    Conditioning can amplify a total variation error by at most the reciprocal of the larger conditioning probability. Grouping outcomes cannot increase it. Consequently, for two machines on \texttt{G08}, using their common state labels gives
    \begin{align*}
        d(M_P,M_Q)
        &\leq \frac{||P_3-Q_3||_{\operatorname{TV}}}
            {\max\{1-P_2(11),\ 1-Q_2(11)\}} \\
        &\leq \frac{||P_3-Q_3||_{\operatorname{TV}}}
            {1-(1-\xi)(1-\xi-\gamma)} \\
        &\leq \gamma^{-1} ||P_3-Q_3||_{\operatorname{TV}}.
    \end{align*}
    Indeed, $p,q \in [\xi,1-\xi]$ and $|p-q| \geq \gamma$ imply $pq \leq (1-\xi)(1-\xi-\gamma)$. Such parameters exist only if $\gamma \leq 1-2\xi$. The same argument applies to \texttt{G12} after exchanging the roles of $0$ and $1$ in the calculation.

    The remaining graphs satisfy even simpler bounds. On \texttt{G05}, \texttt{G07}, and \texttt{G09}, the last observed symbol determines the current state, so the stationary edge distribution is obtained by grouping the two-symbol probabilities. Thus $d(M_P,M_Q) \leq ||P_2-Q_2||_{\operatorname{TV}}$. On \texttt{G04}, \texttt{G06}, \texttt{G10}, and \texttt{G11}, direct calculation of the stationary edge weights gives $d(M_P,M_Q) \leq ||P_1-Q_1||_{\operatorname{TV}}$. The same holds for one-state machines. Finally, \texttt{G03} is deterministic and has no distinct pair on its graph. Since marginalization cannot increase total variation, these observations prove~\eqref{eq:small-class-fixed-graph} for every pair on a common graph in the class.
\end{example}

\begin{example}\label{ex:odd-iid}
    The preceding estimate concerns reconstruction once the graph is fixed. To see why distinguishing different graphs can be more sensitive, let $0 < \gamma \leq \frac{1}{2}$ and take $M_P$ on \texttt{G04} with
    \begin{align*}
        e_P(A,1) = 1,
        \quad e_P(B,0) = \gamma,
        \quad e_P(B,1) = 1-\gamma.
    \end{align*}
    Every step switches the state, so $\pi_P(A)=\pi_P(B)=\frac{1}{2}$. Zeros can occur only at every other position. Equivalently, the number of ones between consecutive zeros is odd. The words $0$ and $01$ synchronize to $A$ and $B$, respectively, and the one-step predictive separation is $\gamma$.

    Let $M_Q$ be the one-state iid machine on \texttt{G02}, with probability $r=\sqrt{1-\gamma}$ of emitting $1$. Both machines belong to $\Theta_{\text{ex}}(2,2,1,\xi,\gamma,\xi/2)$ whenever $0 < \xi \leq 1-r$. All edges of $M_P$ connect distinct states, whereas all edges of $M_Q$ are loops. Their stationary edge distributions therefore have disjoint supports under every state matching, giving $d(M_P,M_Q)=1$.

    Nevertheless, their six-symbol laws are close. Under $P$, a block cannot have zeros at both odd and even positions. Under $Q$, the probability of this event is $(1-r^3)^2$, because the two groups of three positions are independent. The choice of $r$ makes the probability of $111111$ equal under both laws. For any other word whose zeros all occupy one parity, direct calculation gives a larger probability under $P$ than under $Q$. Hence the forbidden event accounts for the entire total variation distance:
    \begin{align*}
        ||P_6-Q_6||_{\operatorname{TV}}
        &= (1-r^3)^2 = \bigl[1-(1-\gamma)^{3/2}\bigr]^2, \\
        \frac{d(M_P,M_Q)}{||P_6-Q_6||_{\operatorname{TV}}}
        &= \frac{1}{\bigl[1-(1-\gamma)^{3/2}\bigr]^2}
        \sim \frac{4}{9\gamma^2}
        \qquad (\gamma \to 0).
    \end{align*}
    At this same horizon, every pair on a common graph satisfies $d(M_P,M_Q) \leq \gamma^{-1} ||P_6-Q_6||_{\operatorname{TV}}$ by~\eqref{eq:small-class-fixed-graph} and marginalization. Thus recovering probabilities on a fixed known graph and identifying the unknown graph itself can have very different sensitivity. Here the two stationary state masses remain $\frac{1}{2}$, while predictive separation and positive emission probabilities tend to zero. The comparison lets $\xi$ decrease with $\gamma$, for example by taking $\xi=\gamma/4$. It does not give a $\gamma^{-2}$ rate with $\xi$ held fixed.
\end{example}

\subsection{Examples and instability at the boundary}
The margins $\gamma$ and $\xi$ exclude two different boundary phenomena. Distinct states can lose their predictive separation, or transitions can become so rare that a state disappears from the stationary process. The following examples show how these mechanisms affect reconstruction.

\begin{example}[Merging states]\label{ex:merging-states}
    For $0 < h \leq \frac{1}{4}$, let $M_P$ be the binary machine
    
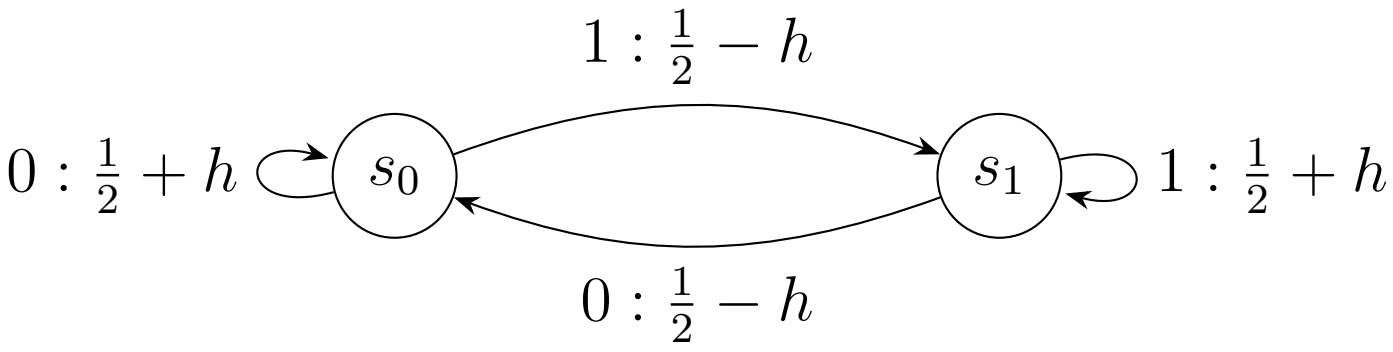
\begin{center}
        \begin{tikzpicture}[>=Stealth, every state/.style={minimum size=8mm}, every edge/.style={draw,->}]
            \node[state] (s0) at (0,0) {$s_0$};
            \node[state] (s1) at (4,0) {$s_1$};
            \path (s0) edge[loop left] node {$0:\frac{1}{2}+h$} (s0)
                       edge[bend left=20] node[above] {$1:\frac{1}{2}-h$} (s1)
                  (s1) edge[loop right] node {$1:\frac{1}{2}+h$} (s1)
                       edge[bend left=20] node[below] {$0:\frac{1}{2}-h$} (s0);
        \end{tikzpicture}
    \end{center}
    The state $s_i$ records the last observed symbol $i$, so $\delta_P(s_i,x) = s_x$. Each symbol synchronizes to its corresponding state, and $\pi_P(s_0) = \pi_P(s_1) = \frac{1}{2}$. For $h > 0$ the two states give different predictions. As $h \to 0$, their emission distributions both tend to the fair coin distribution. At the boundary they describe the same future law, so the limiting process has a one-state $\epsilon$-machine $M_Q$:
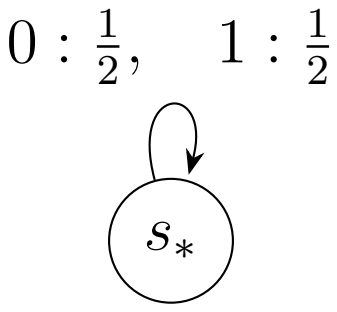
    \begin{center}
        \begin{tikzpicture}[>=Stealth, every state/.style={minimum size=8mm}, every edge/.style={draw,->}]
            \node[state] (s) at (0,0) {$s_*$};
            \path (s) edge[loop above] node {$0:\frac{1}{2},\quad 1:\frac{1}{2}$} (s);
        \end{tikzpicture}
    \end{center}
    For every fixed $n$, the block probabilities $P_n(w)$ converge to $Q_n(w) = 2^{-n}$. Nevertheless, the machine distance stays away from zero. Matching $s_*$ to $s_0$ leaves only the edge $(s_0,0,s_0)$ in the common support, with shared mass $\frac{1}{4} + \frac{h}{2}$. Matching it to $s_1$ gives the same shared mass. Thus
    \begin{align*}
        ||P_n - Q_n||_{\operatorname{TV}} &\longrightarrow 0
        \quad \text{for every fixed } n, \\
        d(M_P,M_Q) &= \frac{3}{4} - \frac{h}{2}
        \longrightarrow \frac{3}{4}.
    \end{align*}
    All positive emissions remain at least $\frac{1}{4}$ and each state remains of mass $\frac{1}{2}$. The failing condition is predictive separation: $||P_1(\cdot \mid s_0) - P_1(\cdot \mid s_1)||_{\operatorname{TV}} = 2h \to 0$.\footnote{Henter and Kleijn~\cite[Section~5]{Henter_Kleijn_2013} study the same two-state process under the name \emph{flip process}. Here the two causal states merge into one as predictive separation vanishes. In their example, for fixed $h > 0$, even arbitrarily weak observation noise can give the observed process infinitely many causal states.} This illustrates why a uniform positive separation margin $\gamma>0$ is needed for the stability result: arbitrarily accurate block probabilities can accompany a substantial error in the reconstructed machine.
\end{example}

\begin{example}[Disappearing edges and a vanishing state]\label{ex:disappearing-edges}
    Consider a parameterized version of the Even Process from Example~\ref{ex:golden-mean-even}. For $0 < p \leq \frac{1}{2}$, let $M_P$ have the transitions
    
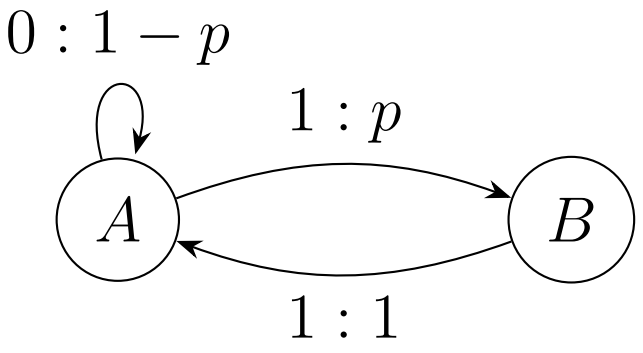
\begin{center}
        \begin{tikzpicture}[>=Stealth, every state/.style={minimum size=8mm}, every edge/.style={draw,->}]
            \node[state] (A) at (0,0) {$A$};
            \node[state] (B) at (3,0) {$B$};
            \path (A) edge[loop above] node {$0:1-p$} (A)
                      edge[bend left=20] node[above] {$1:p$} (B)
                  (B) edge[bend left=20] node[below] {$1:1$} (A);
        \end{tikzpicture}
    \end{center}
    This machine is exact, with $0$ synchronizing to $A$ and $01$ to $B$. Its stationary masses are $\pi_P(A) = \frac{1}{1+p}$ and $\pi_P(B) = \frac{p}{1+p}$, and its nonzero edge weights are
    \begin{align*}
        \Gamma_P(A,0,A) &= \frac{1-p}{1+p}, \\
        \Gamma_P(A,1,B) = \Gamma_P(B,1,A) &= \frac{p}{1+p}.
    \end{align*}
    As $p \to 0$, visits to $B$ become rare and both edges emitting $1$ lose their stationary mass. At $p=0$, state $B$ is never visited under stationarity. The observed sequence then consists entirely of zeros and is generated by a one-state machine $M_Q$ with a single $0$-loop of weight $1$.

    Matching the state of $M_Q$ to $A$ gives shared edge mass $\frac{1-p}{1+p}$, while matching it to $B$ gives none. Hence
    \begin{align*}
        d(M_P,M_Q) = 1 - \frac{1-p}{1+p}
        = \frac{2p}{1+p} \longrightarrow 0.
    \end{align*}
    Thus, as $p$ tends to zero, the two-state machines approach the one-state machine in the metric $d$. Predictive separation remains at least $\frac{1}{2}$ at horizon one, since $||P_1(\cdot \mid A) - P_1(\cdot \mid B)||_{\operatorname{TV}} = 1-p$. The emission probability $e_P(A,1) = p$ and the stationary mass $\pi_P(B)$ both tend to zero. A fixed lower bound $\xi > 0$ on positive emission probabilities keeps $p \geq \xi$ and thus excludes this limit.
\end{example}

\section{Beyond exact synchronization}\label{sec:beyond}
\subsection{Asymptotic synchronization}
For a nonexact machine, a finite word leaves uncertainty about the current state. For a machine $M$ with stationary law $P$ and $L \geq 1$, define its mean state uncertainty by
\begin{align*}
    u_M(L) = \mathbb{E}_P\left[
    1 - \max_{s \in \mathcal{S}} P(S_0 = s \mid X_{-L+1}^0)
    \right].
\end{align*}
The quantity $u_M(L)$ is the smallest probability of misclassifying the current state from the last $L$ observations. For every finite generator $\epsilon$-machine, the mean state uncertainty tends to zero at least exponentially fast~\cite{Travers_Crutchfield_2011a,Travers_Crutchfield_2011b,Travers_Crutchfield_2025}. The constants in this bound may depend on the machine. Uniform results require a bound that holds throughout the class.

\begin{example}\label{ex:abc-mean-uncertainty}
    Return to the ABC process from Example~\ref{ex:alternating-biased-coin}, with $0 < p,q < 1$ and $p \neq q$. Conditional on the initial state, the observations are independent, with probabilities of tossing $1$ alternating between $p$ and $q$. The two initial states have equal prior probability, and distinguishing them is equivalent to distinguishing the current states. Summing the smaller of their two word probabilities gives twice the optimal classification error. Bounding each minimum by the geometric mean yields
    \begin{align*}
        u_M(L) \leq \frac{1}{2}
        \left(\sqrt{pq}+\sqrt{(1-p)(1-q)}\right)^L.
    \end{align*}
    The expression in parentheses is strictly less than one because $p \neq q$. Thus the mean uncertainty decreases exponentially, although no finite word synchronizes the machine.

    Some words remain completely uninformative. For every $n \geq 1$, the word $0^{2n}$ has probability $(1-p)^n(1-q)^n$ from either initial state, so its posterior probabilities are still $\frac{1}{2}$ and $\frac{1}{2}$. This explains why $u_M(L)$ averages over words rather than requiring every word to identify a state accurately.
\end{example}

The following lemma generalizes the geometric mean calculation for the ABC process in Example~\ref{ex:abc-mean-uncertainty}. In a general $\epsilon$-machine, two paths labeled by the same word may end at the same state. We need only consider pairs that end at distinct states, as in Berlinkov's analysis of synchronization rates~\cite[Section~2]{Berlinkov_2014}.

\begin{lemma}\label{lem:uniform-state-uncertainty}
    Let $M$ be a generator $\epsilon$-machine with at most $K$ states. Suppose that for some integer $D \geq 1$ and $0 < \gamma \leq 1$, we have $||P_D(\cdot \mid s) - P_D(\cdot \mid r)||_{\operatorname{TV}} \geq \gamma$ for all distinct states $s,r$. Then for every $L \geq 1$,
    \begin{align*}
        u_M(L) \leq \frac{K-1}{2} \left(\sqrt{1-\gamma^2}\right)^{\lfloor L/D \rfloor},
    \end{align*}
    where the power is taken to be one when $L < D$.
\end{lemma}

\begin{proof}
    By stationarity, $u_M(L)$ is the smallest probability of misclassifying $S_L$ from $X_1^L$. Suppose we observe a word $w$ of length $L$. Among the paths labeled by $w$, choose a most probable one and guess its endpoint. By unifilarity, the path from $s_i$, if admissible, has probability $\pi(s_i) P_L(w \mid s_i)$.

    Each path ending at a different state is at most as probable as the chosen path. As in the ABC example, we bound the smaller of the two probabilities by their geometric mean. Summing over all pairs of paths with distinct endpoints gives
    \begin{align*}
        u_M(L) \leq \sum_{i < j} \sqrt{\pi(s_i)\pi(s_j)}
        \sum_w \sqrt{P_L(w \mid s_i) P_L(w \mid s_j)},
    \end{align*}
    where the inner sum runs over words of length $L$ that are admissible from both $s_i$ and $s_j$ and lead to distinct states.

    Fix $i < j$ and consider successive blocks of $D$ symbols. Once the two paths meet, unifilarity keeps them together along any common continuation. While their endpoints are distinct, let $p$ and $q$ be the laws of the next $D$ symbols from these endpoints. Appending a block $v$ multiplies the geometric mean of the two word probabilities by $\sqrt{p(v)q(v)}$. Applying the Cauchy--Schwarz inequality to $|p(v)-q(v)| = |\sqrt{p(v)}-\sqrt{q(v)}|(\sqrt{p(v)}+\sqrt{q(v)})$ gives
    \begin{align*}
        \sum_{v \in \mathcal{X}^D} \sqrt{p(v)q(v)}
        \leq \sqrt{1-||p-q||_{\operatorname{TV}}^2}
        \leq \sqrt{1-\gamma^2}.
    \end{align*}
    For the empty word the inner sum equals one. After each full block it is at most $\sqrt{1-\gamma^2}$ times its previous value, since we keep only continuations with distinct endpoints. A final block of fewer than $D$ symbols cannot increase the sum, again by Cauchy--Schwarz. The claim follows since there are $\lfloor L/D \rfloor$ full blocks and
    \begin{align*}
        \sum_{i < j} \sqrt{\pi(s_i)\pi(s_j)}
        \leq \frac{1}{2} \sum_{i < j} (\pi(s_i) + \pi(s_j))
        \leq \frac{K-1}{2}.
    \end{align*}
\end{proof}

\subsection{State matching and graph recovery}
A coupling allows the conditional block laws $P_R(\cdot \mid s)$ and $Q_R(\cdot \mid r)$ to be compared even when the machines have different numbers of states.

\begin{definition}
    A \emph{coupling} of stationary distributions $\pi_P$ on $\mathcal{S}_P$ and $\pi_Q$ on $\mathcal{S}_Q$ is a probability distribution $\kappa$ on $\mathcal{S}_P \times \mathcal{S}_Q$ with these marginals. Thus
    \begin{align*}
        \sum_{r \in \mathcal{S}_Q} \kappa(s,r) = \pi_P(s),
        \qquad
        \sum_{s \in \mathcal{S}_P} \kappa(s,r) = \pi_Q(r).
    \end{align*}
\end{definition}

\begin{lemma}\label{thm:predictive-coupling}
    Let $M_P$ and $M_Q$ be finite-state generator $\epsilon$-machines over $\mathcal{X}$. For integers $L,R \geq 1$, put $\varepsilon = ||\Psi_{L+R}(M_P) - \Psi_{L+R}(M_Q)||_{\operatorname{TV}}$. There exists a coupling $\kappa$ of their stationary state distributions such that, for $(S_P,S_Q)$ with joint law $\kappa$,
    \begin{align*}
        \mathbb{E}_\kappa
        ||P_R(\cdot \mid S_P) - Q_R(\cdot \mid S_Q)||_{\operatorname{TV}}
        \leq 2u_{M_P}(L) + 2u_{M_Q}(L) + 3\varepsilon.
    \end{align*}
\end{lemma}

\paragraph{Proof idea.}
The coupling pairs identical observed words in the two machines as often as their probabilities allow. Given each word, we sample the endpoint state from its posterior distribution. This preserves the stationary state distribution of each machine. To compare the predictions from the two sampled states, we pass through the predictions given their respective observed words. Within each machine, the discrepancy between these two kinds of predictions is controlled by mean state uncertainty. Between the machines, the discrepancy between predictions given observed words is controlled, on average, by the distance between their block distributions. The triangle inequality combines these three contributions. See Appendix~\ref{proof:predictive-coupling} for the full proof.

For the remaining results, fix integers $K,D \geq 1$ and constants $0 < \xi,\gamma,\pi_{\operatorname{min}} \leq 1$. Each machine is assumed to satisfy the regularity conditions
\begin{align}\label{eq:asymptotic-regularity}
    \begin{split}
        1 \leq |\mathcal{S}| &\leq K, \\
        \pi(s) &\geq \pi_{\operatorname{min}}
        \quad \text{for all } s \in \mathcal{S}, \\
        e(s,x) &\in \{0\} \cup [\xi,1]
        \quad \text{for all } s \in \mathcal{S},\ x \in \mathcal{X}, \\
        ||P_D(\cdot \mid s) - P_D(\cdot \mid r)||_{\operatorname{TV}} &\geq \gamma
        \quad \text{for all distinct } s,r \in \mathcal{S}.
    \end{split}
\end{align}

The conditions (\ref{eq:asymptotic-regularity}) are essentially the same as in Definition~\ref{def:regular-class}, except that we impose no bound on the target synchronization radius $L_{\mathrm{tar}}$, which is undefined for nonexact machines.

\begin{proposition}\label{thm:asymptotic-graph-recovery}
    Let $M_P$ and $M_Q$ satisfy~(\ref{eq:asymptotic-regularity}). Fix $L \geq 1$, set $N = L+D+1$ and $\varepsilon = ||\Psi_N(M_P) - \Psi_N(M_Q)||_{\operatorname{TV}}$, and put
    \begin{align*}
        h = \frac{2u_{M_P}(L) + 2u_{M_Q}(L) + 3\varepsilon}{\pi_{\operatorname{min}}}.
    \end{align*}
    If $h < \frac{\gamma\xi}{1+\xi}$, then the machines have the same number of states and admit a bijection $f: \mathcal{S}_P \to \mathcal{S}_Q$ preserving the set of admissible symbols at each state and the successor for each such symbol. Moreover,
    \begin{align*}
        ||P_{D+1}(\cdot \mid s) - Q_{D+1}(\cdot \mid f(s))||_{\operatorname{TV}}
        \leq h
        \quad \text{for every } s \in \mathcal{S}_P.
    \end{align*}
    The bijection satisfying this predictive bound is unique. Uniqueness among all bijections preserving the graphs is not asserted.
\end{proposition}

\paragraph{Proof idea.}
The stationary mass bound converts average predictive closeness into a nearby partner for every state. Separation by $\gamma$ makes that nearby partner unique. To verify that matched states have corresponding successors, we condition on one additional admissible symbol. Conditioning can increase the predictive discrepancy from at most $h$ to at most $h/\xi$. The resulting successor must therefore agree with its previously assigned partner whenever $h/\xi + h < \gamma$, which explains the threshold in the proposition. The correspondence is determined by predictive closeness. A nonexact graph may still have symmetries that preserve its labeled edges.\footnote{In the graph of the ABC process, exchanging $A$ and $B$ preserves every symbol-labeled transition, since both symbols switch the state. It does not preserve the emission probabilities when $p \neq q$. Predictive closeness therefore distinguishes between correspondences that the graph alone cannot distinguish.} See Appendix~\ref{proof:asymptotic-graph-recovery} for the full proof.

\subsection{Structural identifiability and Lipschitz stability}
In this structural extension, quantitative margins enter identifiability itself: they determine how small the synchronization error must be and hence how long a word is needed. For exact machines in the previous section, qualitative distinctness sufficed for the structural identifiability horizon, and quantitative margins entered at the stability stage. The classical identifiability horizon in Theorem~\ref{thm:finite-state-identifiability} remains available without these margins.

\begin{theorem}\label{thm:asymptotic-identifiability}
    Assume~(\ref{eq:asymptotic-regularity}), fix $L \geq 1$, and retain $N$, $\varepsilon$, and $h$ from Proposition~\ref{thm:asymptotic-graph-recovery}. Set
    \begin{align*}
        \theta_L = \min\left\{
        \frac{\gamma\xi}{1+\xi},
        \frac{\xi}{16(L+2K-1)}
        \right\}.
    \end{align*}
    If $h < \theta_L$, then under the graph identification $f$,
    \begin{gather*}
        \Delta_e := \max_{s \in \mathcal{S}_P} ||e_P(s,\cdot) - e_Q(f(s),\cdot)||_{\operatorname{TV}}
        \leq \frac{8}{3\pi_{\operatorname{min}}} ||P_{L+1} - Q_{L+1}||_{\operatorname{TV}}, \\
        d(M_P,M_Q) \leq \left(1+\frac{K-1}{2\xi}\right) \frac{8}{3\pi_{\operatorname{min}}} ||P_{L+1} - Q_{L+1}||_{\operatorname{TV}}.
    \end{gather*}
    In particular, if $\frac{2u_{M_P}(L)+2u_{M_Q}(L)}{\pi_{\operatorname{min}}} < \theta_L$, equality of the block laws at horizon $L+D+1$ implies $M_P \cong M_Q$.
\end{theorem}

\paragraph{Proof idea.}
The condition $h < \theta_L$ uses blocks of length $L+D+1$. Once it holds, blocks of length $L+1$ control the error in the stationary edge probabilities. The main difficulty is that even a highly informative word may leave some uncertainty about the current state. Consequently, the distribution of the next symbol is a mixture of emission distributions. Approximating this mixture by a single emission distribution introduces an error that may persist even when the observable block laws coincide. To overcome this difficulty, we first identify the states of the two machines through the bijection supplied by Proposition~\ref{thm:asymptotic-graph-recovery}. Fix a state $s$ attaining the largest emission discrepancy $\Delta_e$. After observing an admissible word $w$ of length $L$, we write
\begin{equation}\label{eq:identities-with-remainders}
    \begin{aligned}
        P_1(\cdot \mid w) &= e_P(s,\cdot) + V_P(w), \\
        Q_1(\cdot \mid w) &= e_Q(s,\cdot) + V_Q(w),
    \end{aligned}
\end{equation}
where the remainders account for the contribution of the other states to the predictions. Our goal is to control the difference between these remainders in terms of $\Delta_e$ itself.

We continuously vary the emission probabilities from one machine to the other, keeping their common graph fixed. The tree formula in Theorem~\ref{thm:markov-chain-tree} controls how the stationary state probabilities change along this interpolation. This in turn allows us to control changes in the posterior state probabilities and hence in the remainders. Averaging over words conditional on $S_0 = s$ under $P$, we show that the mean total variation norm of the difference between the remainders is at most $\Delta_e/4$.

The same averaging procedure allows us to bound the discrepancy between the conditional next symbol distributions using the observable block laws at length $L+1$. Subtracting the two identities~\eqref{eq:identities-with-remainders}, applying the triangle inequality and averaging gives
\begin{align*}
    \Delta_e \leq \frac{2}{\pi_{\operatorname{min}}} ||P_{L+1} - Q_{L+1}||_{\operatorname{TV}} + \frac{\Delta_e}{4}.
\end{align*}
Moving the last term to the left gives the asserted emission bound. One more application of Theorem~\ref{thm:markov-chain-tree} controls the discrepancy between the stationary state distributions, allowing us to pass from emission probabilities to stationary edge probabilities.

Averaging over words plays an important role in this argument. Conditioning on a single word can amplify errors considerably when that word is rare. By averaging, we give such words correspondingly little weight. As a result, the local Lipschitz constant is independent of $L$, although the threshold $\theta_L$ still depends on $L$. See Appendix~\ref{proof:asymptotic-identifiability} for the full proof.

To obtain a uniform result, we use the same number $L$ of past observations and the same upper bound on mean state uncertainty for every machine in the class.

\begin{definition}\label{def:asymptotic-regular-class}
    Fix integers $K,D,L \geq 1$, constants $0 < \xi,\gamma,\pi_{\operatorname{min}} \leq 1$, and $u_* \geq 0$. The class $\Theta_{\text{asy}} = \Theta_{\text{asy}}(K,D,\xi,\gamma,\pi_{\operatorname{min}},L,u_*)$ consists of finite-state generator $\epsilon$-machines modulo isomorphism satisfying the regularity conditions~\eqref{eq:asymptotic-regularity} and $u_M(L) \leq u_*$.
\end{definition}

This definition allows both exact and nonexact machines. It bounds the mean uncertainty after $L$ observations, without requiring a finite synchronizing word. The other conditions retain their earlier roles: they bound the number of states, keep stationary masses and positive emissions away from zero, and keep distinct states predictively separated.

As in the exact regular class, the other assumptions imply $\pi(s) \geq \xi^{K-1}/K$. This possibly pessimistic bound remains a valid choice of $\pi_{\operatorname{min}}$, while a larger lower bound can be used when available.

The class $\Theta_{\text{asy}}$ is compact in $d$ for every $u_* \geq 0$. To apply the compactness argument from the Proposition~\ref{prop:regular-class-stability}, it suffices to check that the uncertainty bound is a closed condition on each fixed strongly connected unifilar graph. By the definition of $u_M(L)$,
\begin{align*}
    u_M(L) = 1 - \sum_{w \in \mathcal{X}^L} \max_{s \in \mathcal{S}}
    P(X_{-L+1}^0 = w, S_0 = s).
\end{align*}
Each joint probability in this sum is a coordinate of $\pi T^{(w)}$ and hence depends continuously on the emission probabilities. Thus $u_M(L)$ is continuous on each graph, and the bound $u_M(L) \leq u_*$ is preserved in the limit. The proof of the Proposition~\ref{prop:regular-class-stability} also gives continuity of $\Psi_N$ for every fixed $N$. At $N = 2K-1$, Theorem~\ref{thm:finite-state-identifiability} gives injectivity, so compactness implies that the inverse on $\Psi_N(\Theta_{\text{asy}})$ is uniformly continuous. The following corollary gives an explicit Lipschitz bound at the structural horizon $L+D+1$ when $u_*$ is sufficiently small.

\begin{corollary}\label{cor:asymptotic-uniform-stability}
    Let $\Theta_{\text{asy}}$ be the nonempty class from Definition~\ref{def:asymptotic-regular-class}, and let $\theta_L$ be as in Theorem~\ref{thm:asymptotic-identifiability}. Suppose that $4u_* < \pi_{\operatorname{min}}\theta_L$. Put
    \begin{align*}
        \tau = \frac{\pi_{\operatorname{min}}\theta_L-4u_*}{3} > 0,
        \qquad C = \left(1+\frac{K-1}{2\xi}\right)\frac{8}{3\pi_{\operatorname{min}}}.
    \end{align*}
    Then $\Psi_{L+D+1}$ identifies $\Theta_{\text{asy}}$. For any $M_P,M_Q \in \Theta_{\text{asy}}$, write $\varepsilon = ||\Psi_{L+D+1}(M_P) - \Psi_{L+D+1}(M_Q)||_{\operatorname{TV}}$. If $\varepsilon < \tau$, graph recovery holds and $d(M_P,M_Q) \leq C ||P_{L+1} - Q_{L+1}||_{\operatorname{TV}} \leq C\varepsilon$ by marginalization. For every pair in $\Theta_{\text{asy}}$,
    \begin{align*}
        d(M_P,M_Q)
        \leq \min\{1,\ \max\{C,\tau^{-1}\}\varepsilon\}.
    \end{align*}
    Hence the inverse on $\Psi_{L+D+1}(\Theta_{\text{asy}})$ is globally Lipschitz continuous.
\end{corollary}

Under~\eqref{eq:asymptotic-regularity}, we may take $u_*$ equal to the bound in Lemma~\ref{lem:uniform-state-uncertainty}. Since this bound decreases at least exponentially while $\theta_L$ eventually decreases as $1/L$, we have $4u_* < \pi_{\operatorname{min}}\theta_L$ for all sufficiently large $L$. Thus one horizon $L+D+1$ suffices for graph recovery and Lipschitz stability throughout the class defined by~\eqref{eq:asymptotic-regularity}. A sharper bound on mean state uncertainty for a particular family can give a shorter horizon, as in Example~\ref{ex:nonexact-context-product}.

\begin{remark}
    For a pair of exact $\epsilon$-machines, three sufficient identifiability horizons are therefore available: $r+s-1$ from Theorem~\ref{thm:finite-state-identifiability}, $a+b+\mathrm{d}+1$ from Theorem~\ref{thm:structural-identifiability}, and $L+D+1$ from Theorem~\ref{thm:asymptotic-identifiability}. None is uniformly superior, since their relative sizes depend on the state counts, synchronization radii, and quantitative margins. For nonexact machines, the two available horizons are $r+s-1$ and $L+D+1$.
\end{remark}

\subsection{Examples and comparisons}
The first example shows how linearly dependent predictions can still distinguish states. The second shows how the structure of a nonexact machine can give a shorter identifiability horizon than the number of states alone would suggest.

\begin{example}\label{ex:dependent-predictions}
    The coupling argument also applies to exact machines. Consider three states $s_0,s_1,s_2$ over $\mathcal{X}=\{0,1,2\}$, with $\delta(s_i,x)=s_x$ and emission rows, in symbol order $0,1,2$,
    \begin{align*}
        e(s_0,\cdot) &= \left(\frac{3}{5},\frac{1}{5},\frac{1}{5}\right), \\
        e(s_1,\cdot) &= \left(\frac{1}{5},\frac{3}{5},\frac{1}{5}\right), \\
        e(s_2,\cdot) &= \left(\frac{2}{5},\frac{2}{5},\frac{1}{5}\right).
    \end{align*}
    Every symbol determines the next state, and the three emission rows are distinct, so this is an exact $\epsilon$-machine. Nevertheless, for every $n \geq 1$,
    \begin{align*}
        P_n(\cdot \mid s_2)
        = \frac{1}{2}P_n(\cdot \mid s_0)
        + \frac{1}{2}P_n(\cdot \mid s_1).
    \end{align*}
    Indeed, the third emission row is the average of the first two, and after the first symbol the continuation law no longer depends on the starting state. The state $s_2$ is still distinct from both other states and must be retained. Lemma~\ref{thm:predictive-coupling} and the subsequent matching argument require no linear independence of the conditional laws. Their pairwise separation suffices.
\end{example}

\begin{example}\label{ex:nonexact-context-product}
    Let $Y$ and $Z$ be independent binary processes. At each time $t$ we observe the pair $(Y_t,Z_t)$. A binary context machine generates $Y$ (Example~\ref{ex:binary-context-machine}). Its state $u \in \{0,1\}^m$ records the last $m$ symbols of $Y$, where $m \geq 1$. Choose its $2^m$ probabilities $p_u$ of emitting $1$ to be equally spaced in $[\frac{1}{4},\frac{3}{4}]$. The process $Z$ is the ABC process from Example~\ref{ex:alternating-biased-coin}, with probabilities $\frac{1}{5}$ and $\frac{4}{5}$ of emitting $1$.

    A state of the combined machine records both the context and which coin is used next, giving $K=2^{m+1}$ states. The graph is strongly connected. Different contexts or coins give different predictions for the next pair of symbols. No finite word determines the coin with certainty, so the machine is nonexact. Once $L \geq m$, however, the observed $Y$ symbols determine the context exactly. Only uncertainty about the coin remains, and Example~\ref{ex:abc-mean-uncertainty} gives $u_M(L) \leq \frac{1}{2}(\frac{4}{5})^L$.

    Each joint emission has probability at least $\frac{1}{4}\cdot\frac{1}{5}$, each context has stationary probability at least $4^{-m}$, and adjacent values of $p_u$ differ by $1/[2(2^m-1)]$. Hence valid regularity bounds are
    \begin{align*}
        \xi = \frac{1}{20},
        \quad \pi_{\operatorname{min}} = \frac{4^{-m}}{2},
        \quad D = 1,
        \quad \gamma = \frac{1}{2(2^m-1)}.
    \end{align*}
    Substituting these bounds and $u_* = \frac{1}{2}(\frac{4}{5})^L$ into Corollary~\ref{cor:asymptotic-uniform-stability}, the choice $L=16m+64$ satisfies its strict inequality for every $m \geq 1$. Thus a sufficient horizon is $N=16m+66$, whereas the classical state-count bound from Theorem~\ref{thm:finite-state-identifiability} is $2K-1=2^{m+2}-1$. For example, $m=10$ gives $2048$ states and sufficient horizons $226$ and $4095$, respectively.

    The structural bound grows linearly with the context length, while the state count grows exponentially. It applies to $\epsilon$-machines satisfying the same regularity bounds and uncertainty bound, even if their graphs have a different form. This compares two sufficient bounds. It does not assert that the structural horizon is minimal.
\end{example}

\section{Consequences for estimation}\label{sec:estimation}
The inverse bounds transfer errors in empirical block probabilities to errors in the estimated machine. This gives a common estimation argument for both types of regular classes. We first consider exact minimizers and then extend the result to approximate minimizers with vanishing optimization errors.

\begin{theorem}\label{thm:estimation-consistency}
    Fix a nonempty regular class $\Theta_{\text{ex}}$ from Definition~\ref{def:regular-class}, or a class $\Theta_{\text{asy}}$ from Definition~\ref{def:asymptotic-regular-class} satisfying the assumptions of the Corollary~\ref{cor:asymptotic-uniform-stability}, and denote the chosen class by $\Theta$. Let $N$ be its prescribed identifiability horizon, $C_{\mathrm{inv}}$ a global inverse Lipschitz constant, and $\tau > 0$ its graph recovery threshold. Let $\widehat{M}_n \in \Theta$ be a measurable minimum-distance estimator satisfying~(\ref{eq:minimum-distance}) over $\Theta$.

    For a true machine $M_0 \in \Theta$, set $r_n = ||\widehat{z}_n - \Psi_N(M_0)||_{\operatorname{TV}}$, where $\widehat{z}_n$ is given by~(\ref{eq:empirical-block-distribution}). Then
    \begin{align*}
        ||\Psi_N(\widehat{M}_n) - \Psi_N(M_0)||_{\operatorname{TV}}
        \leq 2r_n, \\
        d(\widehat{M}_n,M_0)
        \leq \min\{1,\ 2C_{\mathrm{inv}}r_n\}.
    \end{align*}
    Consequently, $d(\widehat{M}_n,M_0) \to 0$ almost surely for every fixed $M_0 \in \Theta$. Whenever $2r_n < \tau$, the estimate has the correct state count and graph up to state relabeling. This therefore holds eventually almost surely.
\end{theorem}

Since the true machine $M_0$ belongs to the class $\Theta$ over which we minimize, $||\Psi_N(\widehat{M}_n) - \widehat{z}_n||_{\operatorname{TV}} \leq r_n$. The triangle inequality gives the block error bound $2r_n$. Stationarity and ergodicity give $r_n \to 0$ almost surely for the overlapping block frequencies. The inverse bound gives machine consistency, and the positive threshold gives eventual graph recovery.

The same conclusions hold for a measurable approximate minimizer satisfying~(\ref{eq:approximate-minimum-distance}) over $\Theta$, with deterministic tolerances $\eta_n > 0$ tending to zero. The bounds become
\begin{align*}
    ||\Psi_N(\widehat{M}_n) - \Psi_N(M_0)||_{\operatorname{TV}}
    \leq 2r_n+\eta_n, \\
    d(\widehat{M}_n,M_0)
    \leq \min\{1,\ C_{\mathrm{inv}}(2r_n+\eta_n)\}.
\end{align*}
Graph recovery holds whenever $2r_n+\eta_n < \tau$, and hence eventually almost surely. Indeed, approximate minimization gives $||\Psi_N(\widehat{M}_n) - \widehat{z}_n||_{\operatorname{TV}} \leq r_n+\eta_n$, and the remaining steps are unchanged.

Approximate minimizers exist on any nonempty class by the definition of the infimum. For each $n$, fix one for every sample in the finite set $\mathcal{X}^n$. As with exact minimizers, every resulting map into $\Theta$, equipped with its Borel sigma field, is measurable. This establishes existence of consistent estimators on the specified class. Finding such estimates efficiently requires a practical optimization procedure.

\section{Discussion and open problems}\label{sec:discussion}
We have shown how accurately the distribution of a finite observation block must be known to recover a finite $\epsilon$-machine on a prescribed regular class. Below an explicit error threshold, the block distribution determines the symbol-labeled graph up to state relabeling. The error in the stationary edge probabilities is then bounded by a constant times the error in the block distribution. For exact machines, short synchronizing words give an explicit observation horizon. For nonexact machines, a bound on the mean uncertainty about the current state serves the same purpose.

These bounds give a \emph{strong consistency} result for estimation from a single stationary trajectory. On each prescribed regular class, an approximate minimum-distance estimator with vanishing optimization error converges almost surely to each fixed true machine in the total variation distance, minimized over graph permutations. With probability one, it also recovers the correct graph for all sufficiently large sample sizes. Every finite-state $\epsilon$-machine belongs to some class covered by this result. It remains open how to choose the class bounds from the data and carry out the reconstruction efficiently while retaining these guarantees.

The ABC process (Example~\ref{ex:alternating-biased-coin}) illustrates the gap between the current result and the guarantees available for existing reconstruction algorithms. The consistency argument for CSSR requires a synchronizing word for each state~\cite{Shalizi_Shalizi_2004}. In the ABC process however, every finite word is admissible from both states, and the two corresponding paths end in different states. The PAC guarantee for GenESeSS requires that finite histories give only finitely many distinct predictions for the future~\cite{Chattopadhyay_Lipson_2013}. Yet after observing $(10)^k$ the posterior odds of state $A$ against state $B$ are $\left(\frac{p(1-q)}{q(1-p)}\right)^k$. Since $p \neq q$, these odds take infinitely many values as $k$ varies, and so does the probability of observing $1$ next. Weinberger and Feder~\cite{Weinberger_Feder_1994} allow machines without synchronizing words, but require aperiodicity. In the ABC process either symbol switches the state, so the first return to the initial state always occurs after two steps. The stationary process is nevertheless ergodic, and its mean state uncertainty decreases exponentially (Example~\ref{ex:abc-mean-uncertainty}). Thus for sufficiently large $L$ the ABC machine belongs to a regular class on which Theorem~\ref{thm:estimation-consistency} guarantees eventual graph recovery almost surely. One direction worth exploring to address these deficiencies is to combine the state refinement used by CSSR with the approximate synchronization used by GenESeSS.

A further question concerns PAC guarantees for reconstruction. Given an accuracy $\varepsilon$ and a confidence level $1-\alpha$, how long must one trajectory be to recover the correct graph and estimate the machine within distance $\varepsilon$, with probability at least $1-\alpha$ uniformly over a prescribed class? The stability bounds derived here give a sufficient accuracy for the empirical block distribution. Turning this into a sample size bound requires quantitative control of the frequencies of overlapping blocks along the trajectory. Such a bound would complement strong consistency by specifying how much data suffice for a given reconstruction accuracy and confidence.

\appendix
\section{Proofs}\label{app:proofs}
\begin{appendixproof}{the Proposition~\ref{prop:regular-class-stability}}\label{proof:regular-class-stability}
    \paragraph{Compactness of $\Theta_{\text{ex}}$.} There are only finitely many unifilar graphs with at most $K$ states over the alphabet $\mathcal{X}$, up to state relabeling. Retain those that are strongly connected and for which every state is the target of a synchronizing word of length at most $A$. These properties depend only on the graph, so they are preserved when its positive emission probabilities vary.

    Fix one such graph $G$ and consider a sequence of machines in $\Theta_{\text{ex}}$ with this graph and a common state labeling. Each machine is specified by finitely many emission probabilities $e(s,x) \in [0,1]$. By the Bolzano–Weierstrass theorem, the sequence of emission vectors admits a convergent subsequence, so all emission probabilities converge along that subsequence.

    The limiting emissions still sum to one at each state. They remain zero on inadmissible pairs and at least $\xi$ on the edges of $G$, so the graph is unchanged. In particular, strong connectivity and the bound $L_{\mathrm{tar}} \leq A$ are preserved.

    The stationary distribution $\pi$ depends continuously on the emissions. Indeed, the tree formula in Theorem~\ref{thm:markov-chain-tree} expresses each stationary mass as a ratio of polynomials whose denominator is positive on $G$. Hence the limiting stationary masses still satisfy $\pi(s) \geq \pi_{\operatorname{min}}$.

    Likewise, each probability $P_D(w \mid s_i) = \mathbf{e}_i T^{(w)} \mathbf{1}$ is a polynomial in the emissions. The predictive separation inequalities therefore pass to the limit as well. Since $\gamma > 0$, distinct states remain probabilistically distinct, and the limiting machine belongs to $\Theta_{\text{ex}}$.

    Thus the emission vectors of machines in $\Theta_{\text{ex}}$ on $G$ form a compact set.

    Convergence of the emission vectors on $G$ also gives convergence of their stationary edge distributions, since $\Gamma(s,x,r) = \pi(s)e(s,x) \mathbf{1}_{\{\delta(s,x)=r\}}$. The common state labeling is one of the matchings allowed in the definition of $d$, so
    \begin{align*}
        d(M_j,M)
        \leq ||\Gamma_j - \Gamma||_{\operatorname{TV}}
        \longrightarrow 0.
    \end{align*}
    Hence the family of machines in $\Theta_{\text{ex}}$ on $G$, considered modulo isomorphism, is compact in $d$. Since $\Theta_{\text{ex}}$ is the union of these families over finitely many graphs, it is compact as well.

    \paragraph{Continuity of $\Psi_N$ in the metric $d$.}
    Consider two machines in $\Theta_{\text{ex}}$. Extend their stationary edge distributions by zero to a common set of state labels if their state counts differ, and choose a label permutation for which
    \begin{align*}
        d(M_P,M_Q)
        = ||\Gamma_P - \Gamma_Q||_{\operatorname{TV}}.
    \end{align*}
    Suppose an edge $(s,x,r)$ is present in $M_P$ but absent in $M_Q$. Then $\Gamma_P(s,x,r) \geq \pi_{\operatorname{min}}\xi$, whereas $\Gamma_Q(s,x,r) = 0$. Applying the definition of total variation distance to the event consisting of this single edge gives
    \begin{align*}
        d(M_P,M_Q)
        \geq |\Gamma_P(s,x,r) - \Gamma_Q(s,x,r)|
        \geq \pi_{\operatorname{min}}\xi.
    \end{align*}
    The same argument applies with the machines interchanged. Consequently, if $d(M_P,M_Q) < \pi_{\operatorname{min}}\xi$, their graphs coincide.

    Now let $d(M_j,M) \to 0$. For each $j$, relabel the states of $M_j$ so that
    \begin{align*}
        ||\Gamma_j - \Gamma||_{\operatorname{TV}}
        = d(M_j,M) \longrightarrow 0.
    \end{align*}
    For all sufficiently large $j$, the preceding argument ensures that these label permutations also make the graphs coincide. Their state sets coincide as well, since every state has an outgoing edge. The stationary edge probabilities therefore converge entrywise. The identities
    \begin{align*}
        \pi(s) = \sum_{x,r} \Gamma(s,x,r), \qquad
        T_{sr}^{(x)} = \frac{\Gamma(s,x,r)}{\pi(s)}
    \end{align*}
    give convergence of the stationary distributions and symbol matrices, since every denominator is at least $\pi_{\operatorname{min}} > 0$.

    Finally, $P_N(w) = \pi T^{(w)} \mathbf{1}$ gives convergence of every word probability. Since $\mathcal{X}^N$ is finite, this is convergence of  $\Psi_N(M_j)$ to $\Psi_N(M)$ in total variation.

    \paragraph{Existence and uniform continuity of the inverse $\Psi^{-1}_N$.}
    Predictive separation implies $L_{\mathrm{sep}}(M) \leq D$ throughout the class. Corollary~\ref{cor:bounded-radii-identifiability} therefore makes $\Psi_N$ injective for $N = 2A+D+1$. It is a continuous bijection from the compact space $\Theta_{\text{ex}}$ onto its image in the finite probability simplex, which is Hausdorff. Its inverse is consequently continuous and, since its domain is compact, by the Heine-Cantor theorem is uniformly continuous.
\end{appendixproof}

\begin{appendixproof}{Theorem~\ref{thm:known-graph-stability}}\label{proof:known-graph-stability}
    The key idea of this proof is to reconstruct the stationary edge distribution from selected word probabilities and control its change along an interpolation between the two block distributions $P_{A+1}$ and $Q_{A+1}$. We divide this reasoning into five consecutive steps.

    \paragraph{Common synchronizing words.}
    For each state $s$, choose a word synchronizing to $s$ of length at most $A$. We may extend it on the left to an admissible word $u_s$ of length exactly $A$. Indeed, strong connectivity supplies a path of any required length ending at a state from which the original word is admissible. Prepending its labels preserves synchronization to $s$. The same word works for both machines, since admissibility and synchronization depend only on their common graph.
    Observing $u_s$ determines the current state, so
    \begin{align*}
        e_P(s,x) = \frac{P_{A+1}(u_sx)}{P_A(u_s)}
        , \qquad
        e_Q(s,x) = \frac{Q_{A+1}(u_sx)}{Q_A(u_s)}.
    \end{align*}
    For every admissible pair $(s,x)$, the word $u_sx$ can be emitted along a path of length $A+1$. The lower bounds on stationary masses and positive emissions therefore give
    \begin{align*}
        P_{A+1}(u_sx),\ Q_{A+1}(u_sx) \geq \pi_{\operatorname{min}} \xi^{A+1}.
    \end{align*}

    A synchronizing word has a unique target, so the words $u_s$ are distinct for distinct states. Consequently, all words $u_sx$ are distinct, and
    \begin{align*}
        \sum_{s \in \mathcal{S}} \sum_{x \in \mathcal{X}}
        |P_{A+1}(u_sx) - Q_{A+1}(u_sx)|
        \leq 2 ||P_{A+1} - Q_{A+1}||_{\operatorname{TV}}.
    \end{align*}

    \paragraph{Interpolation on the common graph.}
    To compare the reconstructed edge distributions, set
    \begin{align*}
        R_t = (1-t)P_{A+1} + tQ_{A+1}, \qquad t \in [0,1],
    \end{align*}
    and write $R_t(u_s) = \sum_{x \in \mathcal{X}} R_t(u_sx)$.
    The emissions
    \begin{align*}
        e_t(s,x) = \frac{R_t(u_sx)}{R_t(u_s)} =
        \frac{(1-t)P_A(u_s) e_P(s,x) + tQ_A(u_s) e_Q(s,x)}{(1-t)P_A(u_s) + tQ_A(u_s)}
    \end{align*}
    define an irreducible unifilar model on the common graph. Denote its stationary edge distribution by $\Gamma_t$. The conditional probability identities above give $\Gamma_0 = \Gamma_P$ and $\Gamma_1 = \Gamma_Q$. For intermediate values of $t$, we do not require this model to generate the block distribution $R_t$\footnote{Consider two one-state machines over a binary alphabet, with the emission probabilities $e_P(s,1) = \frac{1}{4}$ and $e_Q(s,1) = \frac{3}{4}$. Of course, one-state machines generate iid processes. Take $t=\frac{1}{2}$ and $A=1$, then $R = \frac{1}{2}P_2 + \frac{1}{2} Q_2$. We have $R (X_1 = 1) = \frac{1}{2}$, but $R(X_1 X_2 = 11) = \frac{5}{16}$. If $R$ were block distribution on a one-state graph, we would have $R(X_1 X_2 = 11)=\frac{1}{4}$. We are concerned only to have valid block distributions at both ends, that is $t=0$ and $t=1$.}.

    \paragraph{Reconstruction of the edge distribution.}
    Let $T_t$ be the state transition matrix of the model defined by $e_t$, and let $\pi_t$ be its stationary distribution. Writing $\delta$ for the common transition map, we have
    \begin{align*}
        T_{t,rv}
        = \sum_{y:\,\delta(r,y) = v} e_t(r,y)
        = \frac{\displaystyle
            \sum_{y:\,\delta(r,y) = v} R_t(u_ry)}
        {R_t(u_r)}.
    \end{align*}
    The sum accounts for all symbols that lead from $r$ to $v$.

    Apply Theorem~\ref{thm:markov-chain-tree} to $T_t$. The tree sets $\mathcal{T}_s$ do not depend on $t$, since the same state pairs have positive transition probabilities throughout the interpolation. Every tree $g \in \mathcal{T}_s$ has exactly one outgoing edge from each state other than $s$. Its weight is therefore
    \begin{align*}
        \prod_{(r,v) \in g} T_{t,rv}
        =
        \frac{\displaystyle
            \prod_{(r,v) \in g}
            \left(
                \sum_{y:\,\delta(r,y) = v} R_t(u_ry)
            \right)}
        {\displaystyle \prod_{r \neq s} R_t(u_r)}.
    \end{align*}
    The stationary mass $\pi_t(s)$ is obtained by summing these weights over $\mathcal{T}_s$ and then normalizing over the tree roots $s$. Multiplying every root's total weight by the same positive factor $\prod_r R_t(u_r)$ leaves this normalization unchanged. Thus
    \begin{align*}
        \pi_t(s)
        \propto
        R_t(u_s)
        \sum_{g \in \mathcal{T}_s}
        \prod_{(r,v) \in g}
        \left(
            \sum_{y:\,\delta(r,y) = v} R_t(u_ry)
        \right),
    \end{align*}
    where the proportionality factor is independent of $s$.

    To obtain the stationary weight of an admissible edge, multiply $\pi_t(s)$ by $e_t(s,x) = R_t(u_sx)/R_t(u_s)$. The factor $R_t(u_s)$ cancels, giving
    \begin{align}\label{eq:known-graph-edge-reconstruction}
        \Gamma_t(s,x,\delta(s,x)) = \pi_t(s)\frac{R_t(u_sx)}{R_t(u_s)} 
        \propto R_t(u_sx) \sum_{g \in \mathcal{T}_s} \prod_{(r,v) \in g}
        \left(
            \sum_{y:\,\delta(r,y) = v} R_t(u_ry)
        \right).
    \end{align}
    Hence $\Gamma_t$ is obtained by normalizing the expressions on the right over all admissible pairs $(s,x)$. Their sum equals the sum of the preceding root weights, because $\sum_x R_t(u_sx) = R_t(u_s)$. All other edge entries are zero.

    \paragraph{Sensitivity to a single word probability.}
    We now bound how much the reconstructed probability of a fixed set of edges changes when one selected word probability changes.

    Fix $t \in [0,1]$, an admissible pair $(s_*,x_*)$, and a set of edges $B$. We vary the single word probability $R_t(u_{s_*}x_*)$, denoting its new value by $z > 0$. In \eqref{eq:known-graph-edge-reconstruction}, this means replacing the prefactor $R_t(u_sx)$ by $z$ when $(s,x) = (s_*,x_*)$, and replacing a factor $R_t(u_r y)$ inside a tree weight by $z$ when $(r,y) = (s_*,x_*)$. All other word probabilities remain fixed. Normalize the resulting edge weights and sum those corresponding to edges in $B$. Denote this sum by $F_B(z)$. At the original value of the entry, $F_B(R_t(u_{s_*}x_*)) = \Gamma_t(B)$. Thus $F_B'(z)$ measures the sensitivity of the reconstructed probability of $B$ to this single input.

    This construction is valid for every $z > 0$. For each state $s$, sum the modified values over all symbols admissible from $s$, then divide each of these values by that sum. This gives positive emission probabilities summing to one. In particular, the denominator for state $s_*$ includes the new value $z$ in place of $R_t(u_{s_*}x_*)$. Together with the unchanged transition map $\delta$, these emissions define an irreducible model on the same graph.

    To determine the form of $F_B$, expand the products in \eqref{eq:known-graph-edge-reconstruction}. Each term contains exactly one entry from each state's row: the prefactor supplies the entry for the tree root, and the tree supplies one entry for every other state. Consequently, each term either contains $z$ once or does not contain it at all.

    In the sum of unnormalized weights for edges in $B$, collect the terms containing $z$ into $\alpha z$ and the remaining terms into $\beta$. Applying the same grouping to the weights of all edges gives $\rho z + \sigma$. The four coefficients are nonnegative and independent of $z$, so
    \begin{align*}
        F_B(z) = \frac{\alpha z + \beta}{\rho z + \sigma}.
    \end{align*}
    The numerator includes only some of the terms in the denominator. Hence $0 \leq \alpha \leq \rho$ and $0 \leq \beta \leq \sigma$. Strong connectivity ensures that the denominator is positive.

    Differentiation now gives
    \begin{align*}
        F_B'(z) = \frac{\alpha \sigma - \beta \rho} {(\rho z + \sigma)^2}.
    \end{align*}
    Both $\alpha \sigma$ and $\beta \rho$ belong to $[0,\rho \sigma]$, while $(\rho z + \sigma)^2 \geq 4\rho \sigma z$. Therefore
    \begin{align}\label{eq:known-graph-coordinate-derivative}
        |F_B'(z)| \leq \frac{\rho \sigma}{(\rho z + \sigma)^2} \leq \frac{1}{4z}.
    \end{align}
    If $\rho \sigma = 0$, the derivative vanishes and the bound still holds.

    At $z = R_t(u_ry)$, this is a bound on the partial derivative of the reconstruction with respect to the entry $R_t(u_ry)$. It holds for every admissible pair $(r,y)$ and every set of edges $B$, so the next step can combine these bounds by the chain rule.

    \paragraph{Derivation of the Lipschitz bound.}
    Along the interpolation, every admissible pair $(s,x)$ satisfies
    \begin{align*}
        R_t(u_sx) \geq \pi_{\operatorname{min}} \xi^{A+1},
        \qquad
        \frac{d}{dt} R_t(u_sx)
        = Q_{A+1}(u_sx) - P_{A+1}(u_sx).
    \end{align*}
    Applying the chain rule and the derivative bound \eqref{eq:known-graph-coordinate-derivative}, and integrating over $t \in [0,1]$, gives
    \begin{align*}
        |\Gamma_Q(B) - \Gamma_P(B)|
        &\leq \int_0^1
        \sum_{\substack{(s,x)\\ \text{admissible}}}
        \frac{|Q_{A+1}(u_sx) - P_{A+1}(u_sx)|}
        {4R_t(u_sx)} \, dt \\
        &\leq
        \frac{\displaystyle
            \sum_{s \in \mathcal{S}} \sum_{x \in \mathcal{X}}
            |Q_{A+1}(u_sx) - P_{A+1}(u_sx)|}
        {4\pi_{\operatorname{min}} \xi^{A+1}} \\
        &\leq
        \frac{||P_{A+1} - Q_{A+1}||_{\operatorname{TV}}}
        {2\pi_{\operatorname{min}} \xi^{A+1}}.
    \end{align*}
    In the second line, inadmissible pairs contribute zero. The last inequality is the bound obtained above from distinctness of the selected words.

    Taking the supremum over all sets of edges $B$ gives the same bound for $||\Gamma_P - \Gamma_Q||_{\operatorname{TV}}$. The common state identification is one of the matchings allowed in the definition of $d$, so
    \begin{align*}
        d(M_P,M_Q)
        \leq ||\Gamma_P - \Gamma_Q||_{\operatorname{TV}}
        \leq
        \frac{||P_{A+1} - Q_{A+1}||_{\operatorname{TV}}}
        {2\pi_{\operatorname{min}} \xi^{A+1}}.
    \end{align*}
    Equality of the block laws implies $d(M_P,M_Q)=0$, hence isomorphism. The same inequality gives the Lipschitz bound for the inverse.

    For a single state, the tree products are empty and equal to one, so the argument also covers $A=0$. No predictive separation bound is used.

\end{appendixproof}

\begin{appendixproof}{Theorem~\ref{thm:unknown-graph-stability}}\label{proof:unknown-graph-stability}
    \paragraph{Words that synchronize both machines.}
    Suppose first that $\varepsilon < \tau$. Every admissible word of length $n$ has a stationary probability at least $\pi_{\operatorname{min}} \xi^n$. If a word of length $n \leq 2A+1$ were admissible in only one of the two machines, marginalization would therefore give
    \begin{align*}
        \varepsilon
        \geq ||P_n - Q_n||_{\operatorname{TV}}
        \geq \pi_{\operatorname{min}} \xi^n
        \geq \pi_{\operatorname{min}} \xi^{2A+1}
        > \tau,
    \end{align*}
    a contradiction. Thus the two machines have the same admissible words of every length at most $2A+1$.

    Fix $s \in \mathcal{S}_P$ and choose a word $u_s$ of length at most $A$ synchronizing $M_P$ to $s$. The word $u_s$ is admissible from some state $r \in \mathcal{S}_Q$. Choose a word $v_r$ of length at most $A$ synchronizing $M_Q$ to $r$. Then $w = v_r u_s$ is admissible in $M_Q$, and hence also in $M_P$, since $|w| \leq 2A$. In $M_P$, the suffix $u_s$ forces the final state to be $s$. In $M_Q$, the prefix $v_r$ determines the intermediate state, and unifilarity determines the final state after $u_s$. Thus $w$ synchronizes both machines. Interchanging their roles shows that every state of either machine occurs as an endpoint of such a word.

    \paragraph{Matching states by their predictions.}
    A word that synchronizes both machines gives a candidate pair of states, one in each machine. We now use their predictions to show that each state has exactly one partner.
    
    Put $h = \varepsilon/(\pi_{\operatorname{min}} \xi^{2A})$. If a word $w$ of length at most $2A$ synchronizes the machines to $s$ and $r$, respectively, the conditional future laws after $w$ are $P_D(\cdot \mid s)$ and $Q_D(\cdot \mid r)$. Since $|w|+D \leq 2A+D < N$, the inequality~\eqref{eq:tv-conditioning} gives
    \begin{align*}
        ||P_D(\cdot \mid s) - Q_D(\cdot \mid r)||_{\operatorname{TV}}
        \leq h.
    \end{align*}
    Every state in $\mathcal{S}_P$ has a partner in $\mathcal{S}_Q$ by the preceding construction. No state can have two distinct partners, since their predictive distributions would be at distance at most $2h$, whereas $2h < 2 \xi \gamma (1+\xi)^{-1} \leq \gamma$. 
    This contradicts predictive separation in the other machine. We have therefore a bijection $f: \mathcal{S}_P \to \mathcal{S}_Q$.

    \paragraph{Recovering the labeled transitions.}
    Fix $s$ and a simultaneous synchronizing word $w$ with endpoints $(s,f(s))$. For each symbol $x$,
    \begin{align*}
        P_{|w|+1}(wx) &= P_{|w|}(w)e_P(s,x), \\
        Q_{|w|+1}(wx) &= Q_{|w|}(w)e_Q(f(s),x).
    \end{align*}
    Since $|wx| \leq 2A+1$, the symbol $x$ is admissible from $s$ if and only if it is admissible from $f(s)$. For an admissible pair $(s,x)$, write $s' = \delta_P(s,x)$ and $r' = \delta_Q(f(s),x)$. The word $wx$ synchronizes the two machines to $s'$ and $r'$, respectively. Applying the inequality~\eqref{eq:tv-conditioning} once more, now using $|wx|+D \leq N$, yields
    \begin{align*}
        ||P_D(\cdot \mid s') - Q_D(\cdot \mid r')||_{\operatorname{TV}}
        \leq \frac{h}{\xi} =
        \frac{\varepsilon}{\pi_{\operatorname{min}} \xi^{2A+1}}.
    \end{align*}
    By construction of the state matching, the $D$-symbol predictive laws from $s'$ and its matched state $f(s')$ satisfy $||P_D(\cdot\mid s')-Q_D(\cdot\mid f(s'))||_{\operatorname{TV}}\leq h$. The triangle inequality through $P_D(\cdot\mid s')$ now gives
    \begin{align*}
        ||Q_D(\cdot \mid r') - Q_D(\cdot \mid f(s'))||_{\operatorname{TV}} \leq
        \frac{\varepsilon}{\pi_{\operatorname{min}} \xi^{2A+1}} + h
        = \frac{(1+\xi)\varepsilon} {\pi_{\operatorname{min}} \xi^{2A+1}} < \gamma.
    \end{align*}
    Predictive separation forces $r' = f(s')$, so $f$ preserves the graph.

    Any bijection that preserves labeled edges gives a bijection between the admissible paths labeled by the same word in the two machines. It therefore maps the target of a synchronizing word to its target in the other machine. For each $s$, the simultaneous word constructed above has targets $s$ and $f(s)$. Every graph identification must consequently send $s$ to $f(s)$, proving uniqueness.

    After identifying states through $f$, the machines satisfy the hypotheses of Theorem~\ref{thm:known-graph-stability} with the same parameters $A$, $\xi$, and $\pi_{\operatorname{min}}$. Hence
    \begin{align*}
        d(M_P,M_Q)
        \leq C ||P_{A+1} - Q_{A+1}||_{\operatorname{TV}}
        \leq C\varepsilon.
    \end{align*}
    For $\varepsilon \geq \tau$, the universal bound $d \leq 1$ instead gives $d(M_P,M_Q) \leq \varepsilon \tau^{-1}$. Combining the two cases with $d \leq 1$ proves
    \begin{align*}
        d(M_P,M_Q)
        \leq \min\{1,\ \max\{C,\tau^{-1}\}\varepsilon\}.
    \end{align*}
\end{appendixproof}

\begin{appendixproof}{the Lemma~\ref{thm:predictive-coupling}}\label{proof:predictive-coupling}
    We first couple the last $L$ observations from the two machines. Given the resulting pair of words, we sample the state at the end of each word.
    
    Fix a word $w \in \mathcal{X}^L$ with $P_L(w)>0$. Conditional independence of the past and future given the current state $S_0$ gives
    \begin{align*}
        P_R(\cdot \mid w) = \sum_{s \in \mathcal{S}_P} P(S_0 = s \mid X_{-L+1}^0 = w) P_R(\cdot \mid s).
    \end{align*}
    Fix $s \in \mathcal{S}_P$. By the triangle inequality,
    \begin{align*}
        ||P_R(\cdot \mid w) - P_R(\cdot \mid s)||_{\operatorname{TV}}
        \leq \sum_{r \neq s} P(r \mid w)
        ||P_R(\cdot \mid r) - P_R(\cdot \mid s)||_{\operatorname{TV}}
        \leq 1 - P(s \mid w).
    \end{align*} Hence
    \begin{align*}
        & \sum_{s \in \mathcal{S}_P}
        P(S_0 = s \mid X_{-L+1}^0 = w)
        ||P_R(\cdot \mid s) - P_R(\cdot \mid w)||_{\operatorname{TV}} \\
        & \quad \leq
        1 - \sum_{s \in \mathcal{S}_P}
        P(S_0 = s \mid X_{-L+1}^0 = w)^2 \\
        & \quad \leq
        2\left(1 - \max_{s \in \mathcal{S}_P}
        P(S_0 = s \mid X_{-L+1}^0 = w) \right).
    \end{align*}
    The last inequality follows by bounding the sum of squares below by the square of the largest posterior probability. Averaging over words in $\mathcal{X}^L$ gives the bound $2u_{M_P}(L)$. The same argument applies to $Q$.

    Following the construction in~\cite[proof of Proposition~4.7]{Levin_Peres_2017}, we couple $P_L$ and $Q_L$ by assigning mass $\min\{P_L(w),Q_L(w)\}$ to each pair $(w,w)$ and coupling the remaining masses arbitrarily. By~\eqref{tv_finite}, the probability that the two words differ is $||P_L - Q_L||_{\operatorname{TV}} \leq \varepsilon$.

    For each word $w \in \mathcal{X}^L$ admissible in both machines, the triangle inequality gives
    \begin{align*}
        & \min \{ P_L(w),Q_L(w) \} ||P_R(\cdot \mid w) - Q_R(\cdot \mid w)||_{\operatorname{TV}} \\
        & \quad \leq
        \frac{1}{2}\sum_{v \in \mathcal{X}^R} |P_{L+R}(wv) - Q_{L+R}(wv)| + \frac{1}{2}|P_L(w) - Q_L(w)|.
    \end{align*}
    To see this when $P_L(w) \leq Q_L(w)$, use $P_{L+R}(wv) = P_L(w)P_R(v \mid w)$ and its counterpart under $Q$, adding and subtracting $Q_{L+R}(wv)$. The other case is symmetric. Summing over the common words $w \in \mathcal{X}^L$ bounds the contribution from identical pairs by $2\varepsilon$. The remaining pairs contribute at most $\varepsilon$. Thus the expected total variation distance between the conditional future laws under this coupling of words is at most $3\varepsilon$.

    Given a pair of words $(w, w^\prime)$, independently sample endpoint states $S_P$ and $S_Q$ from $P(S_0 \in \cdot \mid X_{-L+1}^0 = w)$ and $Q(S_0 \in \cdot \mid X_{-L+1}^0 = w^\prime)$, respectively. Denote the resulting joint law of the states by $\kappa$. Its marginals are $\pi_P$ and $\pi_Q$ by the law of total probability and stationarity. This construction preserves the joint distribution of the word and its endpoint state within each machine. Consequently, the first part of the proof bounds the expected distances between the predictions given the endpoint state and those given the word by $2u_{M_P}(L)$ and $2u_{M_Q}(L)$, respectively.
    
    For each pair of words $(w, w^\prime)$ and sampled states, apply the triangle inequality through $P_R(\cdot \mid w)$ and $Q_R(\cdot \mid w^\prime)$. Averaging over the words and states gives
    \begin{align*}
        \mathbb{E}_\kappa
        ||P_R(\cdot \mid S_P) - Q_R(\cdot \mid S_Q)||_{\operatorname{TV}}
        \leq 2u_{M_P}(L) + 2u_{M_Q}(L) + 3\varepsilon.
    \end{align*}

\end{appendixproof}

\begin{appendixproof}{the Proposition~\ref{thm:asymptotic-graph-recovery}}\label{proof:asymptotic-graph-recovery}
    The proof follows in three steps. First, we use the bound on the average distance between the predictive distributions of states paired by the coupling in Lemma~\ref{thm:predictive-coupling} to construct a bijection $f$ between the state sets. Next, we show that each pair of the corresponding states, $s$ and $f(s)$, has the same set of admissible symbols $x$. Finally, we show that $\delta_Q(f(s),x) = f(\delta_P(s,x))$ for every admissible pair $(s,x)$.

    \paragraph{From an average bound to a state matching.}
    Apply Lemma~\ref{thm:predictive-coupling} with $R = D+1$. The resulting coupling $\kappa$ satisfies
    \begin{align*}
        \sum_{s \in \mathcal{S}_P} \sum_{r \in \mathcal{S}_Q} \kappa(s,r) ||P_{D+1}(\cdot \mid s) - Q_{D+1}(\cdot \mid r)||_{\operatorname{TV}} \leq \pi_{\operatorname{min}} h.
    \end{align*}

    For each fixed $s \in \mathcal{S}_P$, nonnegativity of the summands and the marginal identity $\sum_r \kappa(s,r) = \pi_P(s) \geq \pi_{\operatorname{min}}$ give
    \begin{align*}
        \sum_{r \in \mathcal{S}_Q} \frac{\kappa(s,r)}{\pi_P(s)} ||P_{D+1}(\cdot \mid s) - Q_{D+1}(\cdot \mid r)||_{\operatorname{TV}} \leq \frac{\pi_{\operatorname{min}} h}{\pi_P(s)} \leq h.
    \end{align*}
    The weights on the left sum to one, so at least one state $r \in \mathcal{S}_Q$ satisfies
    \begin{align*}
        ||P_{D+1}(\cdot \mid s) - Q_{D+1}(\cdot \mid r)||_{\operatorname{TV}} \leq h.
    \end{align*}
    Interchanging the roles of the two machines shows that, for every $r \in \mathcal{S}_Q$, there likewise exists $s \in \mathcal{S}_P$ satisfying this bound.

    The assumed threshold $h<\gamma \xi (1+\xi)^{-1}$ and $\xi,\gamma \leq 1$ imply
    \begin{align*}
        2h < \gamma
        , \qquad h < \xi
        , \qquad h + \frac{h}{\xi} < \gamma.
    \end{align*}
    If two distinct states of $\mathcal{S}_Q$ satisfied this bound
    for the same $s$, their predictive laws at horizon $D+1$
    would be within $2h$ of each other. Marginalizing to horizon
    $D$ would contradict predictive separation, since $2h < \gamma$.
    The same argument with the machines interchanged shows that
    two distinct states of $\mathcal{S}_P$ cannot satisfy the bound
    for the same $r$. Together with existence in both directions,
    this defines a bijection $f: \mathcal{S}_P \to \mathcal{S}_Q$.
    It is the unique bijection satisfying the asserted predictive bound.

    \paragraph{Symbols admissible from matched states.}
    Projecting the predictive laws of a matched pair onto their first symbol gives
    \begin{align*}
        ||e_P(s,\cdot) - e_Q(f(s),\cdot)||_{\operatorname{TV}} \leq h < \xi.
    \end{align*}
    A symbol admissible from only one of these states would have probability at least $\xi$ there and zero at the other state, contradicting this inequality. Thus $f$ preserves admissible symbols.

    \paragraph{Successors of matched states.}
    It remains to show that following the same symbol from matched states leads to another matched pair. Fix an admissible pair $(s,x)$ and write $s' = \delta_P(s,x)$ and $r' = \delta_Q(f(s),x)$. Under both block laws from the matched states, $P_{D+1}(\cdot \mid s)$ and $Q_{D+1}(\cdot \mid f(s))$, the first symbol equals $x$ with probability at least $\xi$. Conditioning on this event, inequality~\eqref{eq:tv-conditioning} and unifilarity give
    \begin{align*}
        ||P_D(\cdot \mid s') - Q_D(\cdot \mid r')||_{\operatorname{TV}} \leq \frac{h}{\xi}.
    \end{align*}
    Here unifilarity identifies the conditional law of the remaining $D$ symbols with the predictive law from the corresponding successor state after observing $x$. The defining bound for $f$, applied to $s'$ and marginalized to horizon $D$, also gives
    \begin{align*}
        ||P_D(\cdot \mid s') - Q_D(\cdot \mid f(s'))||_{\operatorname{TV}} \leq h.
    \end{align*}
    Consequently,
    \begin{align*}
        ||Q_D(\cdot \mid r') - Q_D(\cdot \mid f(s'))||_{\operatorname{TV}} \leq \frac{h}{\xi} + h < \gamma.
    \end{align*}
    Predictive separation in $M_Q$ forces $r' = f(s')$. Hence $f$ preserves unifilar updates, completing the proof.
\end{appendixproof}

\begin{appendixproof}{Theorem~\ref{thm:asymptotic-identifiability}}\label{proof:asymptotic-identifiability}
    Since $h < \theta_L$, the Proposition~\ref{thm:asymptotic-graph-recovery} provides a bijection $f:\mathcal{S}_P \to \mathcal{S}_Q$ preserving admissible pairs $(s,x)$ and unifilar updates $\delta(s,x)$. Identify the states through $f$, and write $\mathcal{S}$ and $\delta$ for the common state set and transition map. All quantities associated with $Q$ below use this identification. Marginalizing the predictive bound in that proposition to one symbol gives
    \begin{align*}
        \Delta_e = \max_{s \in \mathcal{S}} ||e_P(s,\cdot) - e_Q(s,\cdot)||_{\operatorname{TV}} \leq h.
    \end{align*}

    \paragraph{Averaging over words ending in the chosen state.} In the first step we will show that the state with the largest distance between emission distributions has high posterior probability on average over words ending in that state. Take $s \in \mathcal{S}$ which achieves $\Delta_e$. By Bayes' formula,
    \begin{align*}
        \nu_s(w) := P(X_{-L+1}^0 = w \mid S_0 = s) = \frac{P_L(w) P(s \mid w)}{\pi_P(s)}.
    \end{align*}
    We will use this distribution to average over words throughout the proof. All sums over $w$ run over the words of length $L$ admissible on the common graph. Notice that
    \begin{align*}
        P(s \mid w) (1 - P(s \mid w))
        &\leq \sum_{r \in \mathcal{S}} P(r \mid w) (1 - P(r \mid w))
        \\ &= 1 - \sum_{r \in \mathcal{S}} P(r \mid w)^2
        \\ &\leq 2 \left( 1 - \max_{r \in \mathcal{S}} P(r \mid w) \right).
    \end{align*}
    Multiplying both sides by $P_L(w)/\pi_P(s)$ and summing over words gives
    \begin{align*}
        \sum_w \nu_s(w) (1 - P(s \mid w))
        \leq \frac{2u_{M_P}(L)}{\pi_P(s)} \leq \frac{2u_{M_P}(L)}{\pi_{\operatorname{min}}} \leq h.
    \end{align*}

    \paragraph{Persistence of the posterior bound under interpolation.} In the second step we will show that the posterior probability of the chosen state $s$ remains high on average when we continuously transform one machine into the other. We keep the distribution $\nu_s$ over words fixed throughout the interpolation. For a state $r \in \mathcal{S}$, a symbol $x \in \mathcal{X}$ and $t \in [0,1]$ set
    \begin{align*}
        e_t(r,x) = (1-t) e_P(r,x) + t e_Q(r,x).
    \end{align*}
    These emissions define an irreducible unifilar model on the common graph for every $t$. Denote its state transition matrix, stationary distribution, and stationary joint law by $T_t$, $\pi_t$, and $P^{(t)}$, respectively. In particular, $P^{(0)} = P$ and $P^{(1)} = Q$. The intermediate models need not satisfy the predictive separation or synchronization bounds.

    For an admissible pair $(r,x)$ the relative changes in emissions are bounded,
    \begin{align*}
        \left| \frac{d}{dt} \log e_t(r,x) \right| 
        = \frac{|e_Q(r,x) - e_P(r,x)|}{e_t (r,x)}
        \leq \frac{\Delta_e}{\xi}.
    \end{align*}
    Likewise, for every pair of states $r,v$ joined by an edge from $r$ to $v$,
    \begin{align*}
        T_{t,rv} = \sum_{x: \delta(r,x)=v} e_t(r,x) \geq \xi,
        \qquad  \left|\frac{d}{dt} \log T_{t,rv}\right| \leq \frac{\Delta_e}{\xi}.
    \end{align*}

    Apply Theorem~\ref{thm:markov-chain-tree} to $T_t$. The positive tree sets are independent of $t$, and each tree has $|\mathcal{S}|-1 \leq K-1$ edges. Thus every tree weight satisfies
    \begin{align*}
        \left| \frac{d}{dt}\log \prod_{(r,v) \in g} T_{t,rv} \right| \leq \frac{(K-1)\Delta_e}{\xi}.
    \end{align*}
    The same bound holds for any nonempty sum of these weights. The tree formula expresses $\pi_t(r)$ as one such sum divided by another. Therefore
    \begin{align*}
        \left|\frac{d}{dt}\log \pi_t(r)\right| \leq \frac{2(K-1)\Delta_e}{\xi}.
    \end{align*}
    All these derivatives exist, since the tree weights are polynomials in $t$ and their normalizing denominator remains positive. 
    
    Consider an admissible path with successive states $r_0, \ldots, r_L$ and labels $x_1, \ldots, x_L$. For the word $w = x_1 \cdots x_L$, combining the above bounds gives
    \begin{align*}
        \left| \frac{d}{dt}\log \left( \pi_t(r_0) \prod_{j=1}^L e_t(r_{j-1}, x_j) \right) \right| \leq \frac{(L+2K-2)\Delta_e}{\xi}.
    \end{align*}

    Write $P^{(t)}(w) = P^{(t)}(X_{-L+1}^0 = w)$ and $P^{(t)}(r,w) = P^{(t)}(S_0 = r, X_{-L+1}^0 = w)$. Suppose that some path labeled by $w$ ends at state $r$.\footnote{If no such path exists, the fixed graph ensures that $P^{(t)}(r \mid w) = 0$ for every $t$. Its derivative is then zero, and both the derivative bound and the exponential bound below hold directly.}
    Both probabilities are then sums of positive path weights throughout the interpolation. The logarithmic derivative of each sum is a weighted average of the logarithmic derivatives of its terms, with weights proportional to the path probabilities. Thus the preceding bound applies to both sums.

    Differentiating the ratio $P^{(t)}(r \mid w) = P^{(t)}(r,w) / P^{(t)}(w)$ gives
    \begin{align*}
        \frac{d}{dt} P^{(t)}(r \mid w) = P^{(t)}(r \mid w) \left( \frac{d}{dt} \log P^{(t)}(r,w) - \frac{d}{dt} \log P^{(t)}(w) \right).
    \end{align*}
    Consequently,
    \begin{align*}
        \left| \frac{d}{dt}P^{(t)} (r \mid w) \right| \leq P^{(t)} (r \mid w) \frac{2(L+2K-2)\Delta_e}{\xi}.
    \end{align*}
    Dividing by $P^{(t)}(r \mid w) > 0$ and integrating from $0$ to $t$ gives
    \begin{align*}
        \int_0^t \frac{d}{du} \log P^{(u)} (r \mid w) \, du = \log \frac{P^{(t)} (r \mid w)}{P^{(0)} (r \mid w)} \leq \frac{2t(L+2K-2)\Delta_e}{\xi}.
    \end{align*}
    Hence for every state $r \in \mathcal{S}$,
    \begin{align}
         P^{(t)} (r \mid w) \leq P(r \mid w) \exp\left(\frac{2t(L+2K-2)\Delta_e}{\xi}\right).
    \end{align}
    Summing over the states $r \neq s$ and averaging over $w$ with the weights from the first step gives
    \begin{align*}
        \sum_w \nu_s(w) (1 - P^{(t)}(s \mid w)) \leq h \exp\left(\frac{2t(L+2K-2)\Delta_e}{\xi}\right) \leq 2h.
    \end{align*}
    Indeed, $\Delta_e \leq h < \theta_L$ makes the exponent less than $1/8$, and $e^{1/8} < 2$.

    \paragraph{Controlling the contribution of the other states.} In the third step we will bound the average change in the contribution of the other states to the next symbol distribution in terms of $\Delta_e$. After observing an admissible word $w \in \mathcal{X}^L$, the next symbol distribution is a mixture over the hidden states,
    \begin{align*}
        P^{(t)} (X_1 = \cdot \mid X_{-L+1}^0 = w) &= \sum_{r \in \mathcal{S}} P^{(t)} (r \mid w) e_t(r, \cdot) 
        \\ &= e_t(s, \cdot) + \sum_{r\neq s} P^{(t)} (r \mid w) \left( e_t(r, \cdot) - e_t(s, \cdot) \right).
    \end{align*}
    Denote the last sum by $V_t(w)$. At the endpoints of the interpolation, $V_0(w) = V_P(w)$ and $V_1(w) = V_Q(w)$. Bounding $V_0(w)$ and $V_1(w)$ separately can leave a positive error bound even when $\varepsilon = 0$. To control their difference in terms of $\Delta_e$, we differentiate along the interpolation,
    \begin{align*}
        \frac{d}{dt} V_t (w) = &\sum_{r\neq s} \frac{d}{dt} P^{(t)}(r \mid w) \left( e_t(r, \cdot) - e_t(s, \cdot) \right)
        \\ + & \sum_{r\neq s} P^{(t)}(r \mid w) \left( \frac{d}{dt} e_t(r, \cdot) - \frac{d}{dt} e_t(s, \cdot) \right).
    \end{align*}
    For signed vectors of total mass zero we define the total variation norm as half the $\ell^1$ norm. The distance between any two emission distributions is at most one, and the norm of the derivative of each emission distribution is at most $\Delta_e$. Combining these bounds with the posterior derivative bound gives
    \begin{align*}
        \left\| \frac{d}{dt} V_t(w) \right\|_{\operatorname{TV}}
        \leq 2 \Delta_e \left( 1+ \frac{L+2K-2}{\xi}\right) ( 1 - P^{(t)}(s \mid w)).
    \end{align*}

    Averaging and using the preceding step, we obtain
    \begin{align*}
        \sum_w \nu_s(w) \left\| \frac{d}{dt} V_t(w) \right\|_{\operatorname{TV}}
        \leq 4h\Delta_e \left(1 + \frac{L+2K-2}{\xi}\right)
        \leq \frac{\Delta_e}{4},
    \end{align*}
    where the last inequality follows from the assumptions that $\xi \leq 1$ and $h < \xi / (16(L+2K-1))$. Thus,
    \begin{align*}
        \sum_w \nu_s(w) ||V_1(w) - V_0(w)||_{\operatorname{TV}}
        \leq \int_0^1 \sum_w \nu_s(w) \left\| \frac{d}{dt} V_t(w) \right\|_{\operatorname{TV}} \, dt
        \leq \frac{\Delta_e}{4}.
    \end{align*}

    \paragraph{Bounding the emission discrepancy using block probabilities.} In the fourth step we will use the closeness of the block distributions of length $L+1$ to bound the average distance between the conditional next symbol distributions. We average over words with respect to the same distribution $\nu_s$ as in the previous steps. By stationarity, $P_L(w) P_1(x \mid w) = P_{L+1}(wx)$, and likewise for $Q$. Adding and subtracting $Q_{L+1}(wx)$ gives
    \begin{align*}
        &P_L(w) ||P_1(\cdot \mid w) - Q_1(\cdot \mid w)||_{\operatorname{TV}} \\
        &\quad \leq \frac{1}{2} \sum_{x \in \mathcal{X}} |P_{L+1}(wx) - Q_{L+1}(wx)| + \frac{1}{2} |P_L(w) - Q_L(w)|.
    \end{align*}

    Summing over words $w$ gives an upper bound of $||P_{L+1} - Q_{L+1}||_{\operatorname{TV}} + ||P_L - Q_L||_{\operatorname{TV}}$. Since $\nu_s(w) \leq P_L(w)/\pi_P(s)$, marginalization yields
    \begin{align*}
        \sum_w \nu_s(w) ||P_1(\cdot \mid w) - Q_1(\cdot \mid w)||_{\operatorname{TV}}
        \leq \frac{2}{\pi_P(s)} ||P_{L+1} - Q_{L+1}||_{\operatorname{TV}}.
    \end{align*}

    At the endpoints of the interpolation,
    \begin{align*}
        P_1(\cdot \mid w) &= e_P(s,\cdot) + V_0(w), \\
        Q_1(\cdot \mid w) &= e_Q(s,\cdot) + V_1(w).
    \end{align*}

    The distance between the two emission rows is $\Delta_e$ for every $w$, since we fixed $s$ in the first step. Subtracting these identities, applying the triangle inequality and averaging with weights $\nu_s(w)$ gives
    \begin{align*}
        \Delta_e \leq \frac{2}{\pi_P(s)} ||P_{L+1} - Q_{L+1}||_{\operatorname{TV}} + \frac{\Delta_e}{4}.
    \end{align*}

    Moving the last term to the left and using $\pi_P(s) \geq \pi_{\operatorname{min}}$ gives
    \begin{align*}
        \Delta_e \leq \frac{8}{3\pi_{\operatorname{min}}} ||P_{L+1} - Q_{L+1}||_{\operatorname{TV}}.
    \end{align*}

    \paragraph{From emissions to stationary edge probabilities.}
    Finally, in the fifth step we will use the bound on $\Delta_e$ to control the distance between the machines. The stationary edge probabilities depend on both the emissions and the stationary state masses, so we first bound $||\pi_P-\pi_Q||_{\operatorname{TV}}$.

    Fix a nonempty proper subset $B \subset \mathcal{S}$ and write $\pi_t(B)=\sum_{r \in B}\pi_t(r)$ and apply Theorem~\ref{thm:markov-chain-tree} once again. The tree formula gives
    \begin{align*}
        \frac{\pi_t(B)}{1-\pi_t(B)} =
        \frac{\displaystyle \sum_{r \in B}\sum_{g \in \mathcal{T}_r} \prod_{(u,v) \in g} T_{t,uv}}
        {\displaystyle \sum_{r \notin B}\sum_{g \in \mathcal{T}_r} \prod_{(u,v) \in g} T_{t,uv}}.
    \end{align*}
    Both sums are positive by irreducibility. As shown above, the logarithmic derivative of each sum of tree weights has absolute value at most $(K-1)\Delta_e/\xi$. Subtracting the logarithmic derivatives of the numerator and denominator therefore gives
    \begin{align*}
        \left| \frac{d}{dt}\log\frac{\pi_t(B)}{1-\pi_t(B)} \right| \leq \frac{2(K-1)\Delta_e}{\xi}.
    \end{align*}

    Since $0<\pi_t(B)<1$, differentiation also gives
    \begin{align*}
        \frac{d}{dt}\log\frac{\pi_t(B)}{1-\pi_t(B)} = \frac{\frac{d}{dt}\pi_t(B)}{\pi_t(B)(1-\pi_t(B))}.
    \end{align*}
    Using $\pi_t(B)(1-\pi_t(B)) \leq \frac{1}{4}$, we obtain
    \begin{align*}
        \left|\frac{d}{dt}\pi_t(B)\right| = \pi_t(B)(1-\pi_t(B)) \left| \frac{d}{dt}\log\frac{\pi_t(B)}{1-\pi_t(B)} \right| \leq \frac{K-1}{2\xi}\Delta_e.
    \end{align*}
    Integrating over $t \in [0,1]$ and taking the supremum over all subsets of $\mathcal{S}$ yields
    \begin{align*}
        ||\pi_P-\pi_Q||_{\operatorname{TV}} \leq \frac{K-1}{2\xi}\Delta_e.
    \end{align*}

    Under the common graph identification, the stationary edge distributions satisfy
    \begin{align*}
        ||\Gamma_P-\Gamma_Q||_{\operatorname{TV}} = \frac{1}{2}\sum_{r \in \mathcal{S}}\sum_{x \in \mathcal{X}} |\pi_P(r)e_P(r,x)-\pi_Q(r)e_Q(r,x)|.
    \end{align*}
    Indeed, for every admissible pair $(r,x)$ the successor is the same in both machines, and all other edge entries are zero. Adding and subtracting $\pi_P(r)e_Q(r,x)$ inside each absolute value separates the change in emissions from the change in stationary masses. The triangle inequality gives
    \begin{align*}
        ||\Gamma_P-\Gamma_Q||_{\operatorname{TV}}
        &\leq \sum_{r \in \mathcal{S}}\pi_P(r) ||e_P(r,\cdot)-e_Q(r,\cdot)||_{\operatorname{TV}}
        \\ &+ \frac{1}{2}\sum_{r \in \mathcal{S}} |\pi_P(r)-\pi_Q(r)| \sum_{x \in \mathcal{X}} e_Q(r,x)
        \\ & \leq \Delta_e + ||\pi_P-\pi_Q||_{\operatorname{TV}}
        \\ & \leq \left(1+\frac{K-1}{2\xi}\right)\Delta_e.
    \end{align*}

    The identification through $f$ is one of the matchings allowed in the definition of $d$. Combining the preceding bounds therefore proves
    \begin{align*}
        d(M_P,M_Q) \leq ||\Gamma_P-\Gamma_Q||_{\operatorname{TV}}
        \leq \left(1+\frac{K-1}{2\xi}\right) \frac{8}{3\pi_{\operatorname{min}}} ||P_{L+1} - Q_{L+1}||_{\operatorname{TV}}.
    \end{align*}

    Finally, under the uncertainty bound in the last assertion of the theorem, equality of the block laws at horizon $L+D+1$ gives $\varepsilon=0$ and $h<\theta_L$. By marginalization, $P_{L+1} = Q_{L+1}$, so the emission bound gives $\Delta_e=0$. Thus the bijection $f$ preserves the emission probabilities as well as admissible symbols and successors. Consequently, $M_P \cong M_Q$.

\end{appendixproof}

\section*{Statements and declarations}
\paragraph*{Funding.}
This research did not receive any specific grant from funding agencies in the public, commercial, or not-for-profit sectors.

\paragraph*{Declaration of competing interests.}
The author declares that there are no known competing financial interests or personal relationships that could have appeared to influence the work reported in this paper.

\paragraph*{Data availability.}
This article is theoretical. No datasets were generated or analyzed during this study.

\paragraph*{Declaration of generative AI and AI-assisted technologies in the manuscript preparation process.}
Generative AI tools, namely GPT-6 Astra, then GPT-6.2 Astra, and then GPT-6.3 Astra models from OpenAI, were used during manuscript preparation for language editing, literature organization, notation consistency checks, and adversarial scrutiny of mathematical arguments. The author reviewed and edited all AI-assisted output and takes full responsibility for the content of the manuscript.

\bibliographystyle{alpha}
\bibliography{references}

\end{document}